\documentclass[11pt]{article}

\usepackage{amsfonts,amsmath,amssymb,amsthm,mathrsfs,color,geometry,cite,graphicx}
\usepackage[hidelinks]{hyperref}

\newtheorem{theorem}{Theorem}[section]
\newtheorem{proposition}[theorem]{Proposition}
\newtheorem{definition}[theorem]{Definition}
\newtheorem{lemma}[theorem]{Lemma}
\newtheorem{corollary}[theorem]{Corollary}
\newtheorem{Remark}[theorem]{Remark}

\numberwithin{equation}{section}
\numberwithin{theorem}{section}

\newcommand{\eps}{\varepsilon}
\newcommand{\R}{\mathbb R}
\newcommand{\T}{\mathbb T}
\newcommand{\N}{\mathbb N}
\newcommand{\Z}{\mathbb Z}
\newcommand{\Lt}{\triangle}
\newcommand{\cE}{\mathcal E}
\newcommand{\cW}{\mathcal W}
\newcommand{\cR}{\mathcal R}

\title{Crystallization in the two-dimensional liquid drop model}

\author{Cyrill B. Muratov\footnote{Dipartimento di Matematica,
    Universit\`a di Pisa, Largo Bruno Pontecorvo 5, 56127 Pisa,
    Italy}}

\date{\today}

\begin{document}

\maketitle

\begin{abstract}
  We prove crystallization of droplets in the periodic two-dimensional
  liquid drop model at low volume fraction, whereby charges interact
  via three-dimensional Coulombic repulsion. To that end, we give an
  analytical solution of the nonlocal isoperimetric problem in which
  the perimeter of a planar set competes with its three-dimensional
  Coulombic self-energy, a planar analog of Gamow's liquid drop
  model. We prove that disks are the unique minimizers for all masses
  up to the threshold at which splitting into two equal disks becomes
  favorable, and that no minimizers exist beyond it. A sharp
  scale-invariant inequality between the perimeter and the Coulombic
  energy shows that disks of a particular area are the only sets
  that minimize the energy per unit mass. The proofs
  rest on a calibration of the Coulombic energy by Fenchel–Legendre
  duality, using the potential of a disk transplanted along the
  distance to the boundary. For each fixed $N$ compatible with the
  triangular lattice, we consider box sizes for which the total mass
  is $N$ times the optimal droplet mass. Building on recent results
  for point charges, we show that at sufficiently low volume fraction
  the minimizers of the periodic problem are exactly triangular
  Bravais lattices of $N$ identical, nearly circular droplets. For every
  sufficiently small volume fraction, exact crystallization holds
  throughout an interval of box sizes. One can choose these intervals
  so that both their length and the number of droplets grow without
  bound as the volume fraction tends to zero.
\end{abstract}

\newpage

\tableofcontents

\section{Introduction}
\label{sec-intro}

The liquid drop model of the atomic nucleus, introduced by Gamow
\cite{gamow30}, is a classical example of a geometric variational
problem in which a short-range attractive force competes with a
long-range repulsive one. Surface tension favors compact shapes that
minimize the interfacial area. On the other hand, the Coulombic
repulsion of the uniformly distributed charge favors spreading the
charge apart. The same competition governs the Ohta--Kawasaki model of
diblock copolymer melts \cite{ohta86} and many other systems in which
spatial patterns arise from short-range attraction and long-range
repulsion \cite{seul95,andelman09,giuliani09a,m:pre02}, and it has
motivated a large body of mathematical work on nonlocal isoperimetric
problems \cite{cmt:nams17,frank23}. A question of central physical
interest concerns the ground states of such systems in a large domain
with a uniform neutralizing background. At low volume fraction of the
minority phase, the ground states are expected to consist of small
droplets arranged in a periodic lattice
\cite{kmn:cmp16,frank26,emmert20,alberti09,choksi09,choksi10,choksi11}. This
is the situation in the crust of neutron stars
\cite{baym71,pethick95,hashimoto84} and in the spherical phases of
diblock copolymers \cite{ohta86,fredrickson,bates90}.

In this paper we consider the two-dimensional version of this problem,
in which the charges are confined to a plane but interact through the
three-dimensional Coulomb potential. This problem naturally arises in
the studies of cylindrical domains of reversed magnetization in thick
uniaxial ferromagnetic films \cite{kittel49,thiele69}, as well as
charged Langmuir monolayers in weak ionic solutions
\cite[Eq. (11)]{andelman87}, while retaining some of the key features
of the full three-dimensional problem (compare with
\cite{m:pre02,m:cmp10}). In particular, hexagonal arrays of minority
phase domains arising from competition between the line tension and
the three-dimensional Coulombic repulsion have been predicted for
binary mixtures of oppositely charged molecules confined to a surface
\cite{solis05,loverde07,loverde07a} and experimentally observed in
lipid monolayers \cite{mcconnell84,caruso14}.

For $L>0$, let
$\T_L := \R^2/(L\Z\times\sqrt3L\Z)$ be the flat torus with sides $L$
and $\sqrt3L$. The energy of a configuration $u = \chi_\Omega$, where
$\chi_\Omega$ is the characteristic function of a set
$\Omega \subset \T_L$ with prescribed volume fraction
$\bar u \in (0,1)$ is
\begin{align}
  \label{eq:EL}
  E_L(u) := \int_{\T_L}|\nabla u|\,dx +
  \frac12\int_{\T_L}(u-\bar u)(-\Delta)^{-1/2}(u-\bar u)\,dx.
\end{align}
Here $u\in BV(\T_L;\{0,1\})$ satisfies
$\frac1{|\T_L|}\int_{\T_L}u\,dx = \bar u$, and $(-\Delta)^{-1/2}$ is
the inverse of the square root of the Laplacian on functions of zero
mean. In $\R^2$, the kernel associated with $(-\Delta)^{-1/2}$ is
$\frac{1}{2\pi|x|}$, i.e., twice the restriction to the plane of the
fundamental solution of $-\Delta$ in $\R^3$. On $\T_L$, the
corresponding kernel is $\frac{1}{2\pi}G_L$, where $G_L$ is the
periodic Coulomb kernel with a uniform neutralizing background,
normalized to have zero mean (see Section~\ref{sec-setting}).  We are
interested in the low volume fraction regime $\bar u\to0$ on tori
large enough to hold a number $N$ of droplets of size of order one at
mutual distances of order $\bar u^{-1/2}$. In this regime, the
droplets are expected to arrange themselves into a triangular
lattice. Proving this requires two things: identifying the shape and
the size of the droplets, and solving the crystallization problem for
the resulting droplets. For droplets that are small compared with
their mutual distances, the latter reduces at leading order to a
planar version of a Wigner crystallization problem \cite{wigner34}
(for a review, see \cite{lewin22}). Within the class of Bravais
lattices, the optimality of the triangular lattice for the relevant
lattice sums is classical
\cite{rankin53,cassels59,ennola64,diananda64,montgomery88}, and in the
context of circular droplets with two-dimensional Coulombic
interaction it was established in \cite{chen07arma}. Recently, Muratov
and Simon developed a computer-assisted proof of crystallization for
point charges in the plane interacting through the three-dimensional
Coulomb potential, together with a rigidity theorem for near-optimal
configurations \cite{ms:wigner}.

In the three-dimensional periodic problem, Kn\"upfer, Muratov and
Novaga \cite[Theorem~3.6]{kmn:cmp16} showed that, along a subsequence,
almost all droplets approach minimizers of the energy per unit mass of
an isolated droplet. In the thermodynamic limit, Emmert, Frank and
K\"onig \cite{emmert20} obtained the leading term of the low-density
expansion of the energy per unit volume. Frank, Lewin and Seiringer
\cite{frank26} showed that the next term is determined by the Jellium
energy. In two dimensions with a screened kernel, minimizers at low
density consist of well separated, nearly identical, approximately
circular droplets \cite{m:cmp10}. Goldman, Muratov and Serfaty
established the limiting droplet density \cite{gms:arma13} and derived
the renormalized energy governing the arrangement of the droplets
\cite{gms:arma14}.  These results left open the question of exact
droplet arrangement.

The purpose of this paper is to prove crystallization of droplets in
the periodic two-dimensional liquid drop model at sufficiently low
volume fraction. Our main result, Theorem~\ref{t:exact}, concerns
rectangular tori of aspect ratio $\sqrt3$. For each fixed $N$
compatible with the triangular lattice, we choose $L$ so that
$\sqrt3\,\bar u L^2=Nm_*$, where $m_*=3\pi^2/2$ (see below for the
significance of this constant). For these box sizes and sufficiently
small $\bar u$, the minimizers are exactly triangular Bravais lattices
of $N$ identical droplets. Each droplet has the hexagonal symmetry of
the lattice, and it differs by $O(\bar u^{7/2})$ from the disk of
radius $\sqrt{3\pi/2}$. The proof proceeds in three steps. First, for
every fixed compatible $N$, we show that minimizers consist of exactly
$N$ droplets close to optimal disks whose centers, rescaled by the
interdroplet distance, converge to a triangular lattice, and we obtain
the two-term expansion of the minimal energy (Theorem~\ref{t:main}).
Second, we prove that the minimum of the point-charge energy at the
triangular lattice is nondegenerate for every compatible $N$
(Theorem~\ref{t:ND}). We combine the local quadratic bound for the
calibration deficit in \cite{ms:wigner} with a discrete Korn
inequality on the triangular lattice. Third, we combine this
nondegeneracy with the strict stability of the optimal disk to prove
local strict convexity of the energy in the droplet centers and
shapes, modulo translations. Local uniqueness and the symmetries of
the lattice then force exact periodicity.

To carry out this program, we need a precise understanding of the
single-droplet problem in the whole plane, in which the perimeter of a
set $\Omega\subset\R^2$ competes with its Coulombic self-energy. The
energy consistent with \eqref{eq:EL} is
\begin{align}
  \label{eq:Einf0}
  E_\infty(u) := \int_{\R^2}|\nabla u|\,dx + {1\over4\pi}\int_{\R^2}
  \int_{\R^2}{u(x)\,u(y)\over|x-y|}\,dx\,dy, \qquad u\in
  BV(\R^2;\{0,1\}).
\end{align}
For $u=\chi_\Omega$, we call $m:=\int_{\R^2}u\,dx=|\Omega|$ the
mass of $\Omega$. We seek global minimizers at prescribed mass $m>0$.
Specifically, we need to identify the sets that minimize the energy
per unit mass, establish strict convexity of the minimum energy as a
function of mass near the optimal mass, and prove strict stability of
the optimal set. This problem is of independent
interest. It was studied in \cite{km:cpam13} as part of the analysis
of planar nonlocal isoperimetric problems with Riesz kernels, where it
was shown that there are critical masses $0 < m_0\leq m_1\leq m_2$
such that the disk is the unique minimizer for $m\leq m_0$, minimizers
exist for $m\leq m_1$, and no minimizers exist for $m > m_2$. The
planar analog of the three-dimensional conjecture of Choksi and
Peletier \cite[Conjecture~6.1]{choksi11} for \eqref{eq:Einf0} asserts
that all three masses coincide with the mass
$m_{c1} = 3 \pi^2 / \sqrt{2}$, at which a single disk and two disks of
half the mass infinitely far apart have the same energy. For Riesz
kernels $|x-y|^{-\alpha}$ with sufficiently small $\alpha>0$, such a
conjecture was proved in \cite{km:cpam13,mz:agag15}. For the Coulomb
kernel in \eqref{eq:Einf0}, Frank and Nam \cite[Theorem~1]{frank21}
established existence of minimizers up to and including
$m_{c1}$. Adapting the cutting argument of Frank, Killip and Nam
\cite{frank16} to the plane gives $m_2\leq4\pi^2$ (Lemma~\ref{l:cut},
see also \cite[Lemma~7]{frank21}). In three dimensions, the analogous
classification for the Coulomb kernel was recently obtained by Chodosh
and Gianocca \cite{chodosh26}; see also
\cite{km:cpam14,julin14,lu14,frank15,bonacini14,figalli15,deng26}. Very
recently \cite{luo26:gamow}, Luo and Wei gave a computer-assisted
proof of the above conjecture for the energy in \eqref{eq:Einf0}.

We give a complete solution of the whole-plane problem independently
of \cite{luo26:gamow}. We prove the sharp scale-invariant inequality
$P(\Omega)\,V(\Omega)\geq\frac{32}{3}|\Omega|^2$, where $P(\Omega)$ is
the perimeter and $V(\Omega)$ is the Coulombic term associated with
$u = \chi_\Omega$ for $\Omega \subset \R^2$ in \eqref{eq:Einf0}, with
equality only for disks (Theorem~\ref{t:A}). It identifies the minimal
energy per unit mass and shows that it is attained only by disks of
area $m_*=3\pi^2/2$. We then show that disks are the unique minimizers for
all masses up to $m_{c1}$, and that there are no minimizers beyond
$m_{c1}$ (Theorem~\ref{t:B}). Hence $m_0 = m_1 = m_2 = m_{c1}$
(Corollary~\ref{c:masses}). The proofs are analytic and use no
numerical computation. The main tool is a calibration for $V$ obtained
by Fenchel--Legendre duality for the Dirichlet energy in $\R^3$. The
trial function is the potential of the unit disk, transplanted along
the signed distance to the outer boundary of the competitor, an idea
inspired by \cite{dmss:26+}. Combined with the Steiner-type
inequalities of Fiala--Hartman and Sz.-Nagy for inner and outer
parallel curves, respectively, this gives an affine lower bound for
$V$ in terms of the enclosed area, the outer perimeter and the total
area of the holes (Proposition~\ref{p:affine}). The same argument also
yields the strict stability of the optimal disk needed for
Theorem~\ref{t:exact} (Lemma~\ref{l:stab}).

Several immediate extensions are natural. The proof of
Theorem~\ref{t:main} uses the compatibility of the torus only to
identify the minimizers of the point-charge energy. On a general
torus, for example a square one, the same argument shows that the
rescaled droplet centers converge to the minimizers of the
point-charge energy on that torus.  Combined with the results of
\cite{ms:wigner} on square tori, this shows that for suitable $N$ the
rescaled droplet centers converge to deformed triangular Bravais
lattices, while for other suitable $N$ no limit configuration is a
Bravais lattice. An exact statement at small but positive volume
fraction on such tori would require a separate analysis of the
stability and symmetries of those
configurations. Theorem~\ref{t:mismatch} allows the mean droplet mass
to vary in the explicit window
$W_N = \big(m_*\sqrt{1 - N^{-1}},\,m_*\sqrt{1 + N^{-1}}\big)$ around
the optimal mass $m_*$.  For compatible $N$, our crystallization
results hold both for fixed $N$ and for $N$ growing sufficiently
slowly as $\bar u\to0$ (Corollary~\ref{c:growingexact}). In fact, for
every sufficiently small $\bar u$ we can choose an interval
$[L_-,L_+]$ of box sizes on which every minimizer consists of exactly
$N(\bar u)$ identical droplets arranged on a triangular lattice
(Corollary~\ref{c:boxsizes}). As $\bar u\to0$, both $N(\bar u)$ and
$L_+-L_-$ tend to infinity, while the relative width of the interval
is of order $1/N(\bar u)$.


An explicit growth rate for $N(\bar u)$ remains open. It would require
estimates uniform in $N$, in particular a Lieb-type separation
estimate for the droplets and a quantitative version of the convexity
argument in Section~\ref{sec:exact}. Our lower bound $cN^{-2}$ on the
smallest nonzero eigenvalue of the Hessian of the point-charge energy
degenerates as $N\to\infty$. Finally, for configurations with one
droplet per cell of a Bravais lattice, the point-charge term is
the Epstein zeta function at $s = \frac12$, which is minimized by
the triangular lattice among lattices of the same covolume
\cite{rankin53,cassels59,ennola64,diananda64,montgomery88}. We expect
the argument of Theorem~\ref{t:main} to yield the asymptotic
optimality of the triangular lattice in this class as the volume
fraction tends to zero with the mass per cell $m\in(0,m_{c1})$
fixed, so that the covolume $m/\bar u$ tends to infinity. This
would require control of degenerating lattices, which we do not
address.

\paragraph{Organization of the paper.} In Section~\ref{sec-setting} we
introduce the whole-plane and the periodic problems, the scaling
regime, and the results on point charges announced in \cite{ms:wigner}
that we rely on. In Section~\ref{sec-main} we state our main results:
the sharp inequality of Theorem~\ref{t:A}, the solution of the
fixed-mass problem in Theorem~\ref{t:B}, the description of minimizers
of the periodic problem in Theorem~\ref{t:main}, the nondegeneracy of
the triangular lattice in Theorem~\ref{t:ND}, the exact
crystallization of Theorem~\ref{t:exact}, and the extension to a
mismatch between the volume fraction and the number of droplets in
Theorem~\ref{t:mismatch}. Section~\ref{sec-main} ends with an outline
of the proofs. In Section~\ref{sec-profile} we derive the properties
of the disk potential, and in Section~\ref{sec-outer} we prove the
affine lower bound for $V$. Section~\ref{sec-wholeplane} collects the
properties of minimizers of the whole-plane problem that we need.
Sections~\ref{sec:A} and~\ref{sec:B} contain the proofs of
Theorems~\ref{t:A} and~\ref{t:B}. In Section~\ref{sec:per} we
establish the estimates for the periodic problem that are needed in
the proof of Theorem~\ref{t:main}, which is given in
Section~\ref{sec-mainproof}. Section~\ref{sec:ND} contains the proof
of Theorem~\ref{t:ND}, and Section~\ref{sec:exact} the proof of
Theorem~\ref{t:exact}. In Section~\ref{sec:mismatch} we extend
Theorems~\ref{t:main} and~\ref{t:exact} to the case in which the mass
per droplet differs from $m_*$ (Theorem~\ref{t:mismatch}) and prove
Corollary~\ref{c:boxsizes} on intervals of box sizes.
Appendix~\ref{sec-app} collects properties of the periodic Coulomb
kernel.

\paragraph*{Notation.} Throughout the paper, $P(\Omega)$, $|\Omega|$
and $\chi_\Omega$ denote the De Giorgi perimeter, Lebesgue measure
and characteristic function of $\Omega$, respectively. We write
$A\,\Delta\,B$ for the symmetric difference of two sets. We denote
by $B_r(x)$ the open disk of radius $r$ centered at $x$ and set
$B_r := B_r(0)$, $B := B_1$ and $e_1 := (1,0)$.
Points of $\R^3$ are written $X = (x,z)$ with $x \in \R^2$,
$z\in\R$. A \emph{hole} of a bounded open set is a bounded connected
component of the complement of its closure. For a lattice
$\Lambda\subset\R^2$, $|x|_\Lambda$ denotes the distance from $x$ to
the origin on the flat torus $\R^2/\Lambda$. We use the constant
\begin{align}
  \label{eq:consts}
  \Xi := \pi^2 - 8 \approx 1.8696 .
\end{align}

\section{Mathematical setting}
\label{sec-setting}

\paragraph{The whole-plane problem.} For a set $\Omega \subset \R^2$
of finite perimeter we write $E_\infty(\Omega) := E_\infty(\chi_\Omega)$,
with $E_\infty$ defined in \eqref{eq:Einf0}, i.e.,
\begin{align}
  \label{eq:E}
  E_\infty(\Omega) = P(\Omega) + {1\over4\pi}V(\Omega), \qquad
  V(\Omega) := \int_\Omega\int_\Omega {1 \over |x-y|}\,dx\,dy,
\end{align}
where $P(\Omega)$ is the De Giorgi perimeter \cite{ambrosio}. The term
$V(\Omega)$ is the Coulombic self-energy of a uniform charge
distribution on $\Omega$ immersed into $\R^3$, and the factor
$\frac1{4\pi}$ makes $E_\infty$ the whole-plane counterpart of
\eqref{eq:EL}. For $m>0$ we consider
\begin{align}
  \label{eq:var}
  \text{minimize} \ E_\infty(\Omega) \ \text{among all} \ \Omega \subset \R^2
  \ \text{subject to} \ |\Omega| = m .
\end{align}
For a disk $B_r$ of radius $r>0$, we have \cite[Corollary~3.5]{km:cpam13}
\begin{align}
  \label{eq:EBR}
  P(B_{r}) = 2\pi r, \qquad V(B_{r}) = {16\pi r^3 \over 3}, \qquad
  E_\infty(B_{r}) = 2\pi r + {4 r^3 \over 3}.
\end{align}
The following facts are established in \cite{km:cpam13}: there exist
universal constants $0 < m_0 \leq m_1 \leq m_2$ such that
\begin{itemize}
\item a minimizer exists for all $0 < m \leq m_1$;
\item for all $0 < m \leq m_0$, the disk of area $m$ is the unique
  minimizer, up to translations and null sets;
\item there is no minimizer for $m > m_2$.
\end{itemize}
We take $m_0$, $m_1$ and $m_2$ to be the optimal constants: $m_0$ is
the supremum of the $m$ such that for every $0 < \widetilde m \leq m$
the disk is the unique minimizer at mass $\widetilde m$; $m_1$ is the
supremum of the $m$ such that minimizers exist for every mass
$0 < \widetilde m \leq m$; and $m_2$ is the infimum of the $m$ such
that there is no minimizer at any mass $\widetilde m > m$. The planar
analogue of \cite[Conjecture~6.1]{choksi11} is that
$m_0 = m_1 = m_2 = m_{c1}$, where
\begin{align}
  \label{eq:mc1}
  m_{c1} := {3\pi^2 \over \sqrt2} \approx 20.94
\end{align}
is the mass at which one disk has the same energy as two infinitely
separated disks of half the mass each. The analogous statement for certain Riesz
kernels was proved in \cite{km:cpam13,mz:agag15}.

A second quantity of interest is the minimal energy per unit mass,
\begin{align}
  \label{eq:fstar}
  f^* := \inf\left\{ {E_\infty(\Omega)\over|\Omega|} : \Omega\subset\R^2,\
  0<|\Omega|<\infty\right\}.
\end{align}
It governs the low-density limit of uniformly charged liquids
\cite{kmn:cmp16}; see Theorem~\ref{t:main}. Among disks,
$E_\infty(B_{r})/(\pi r^2) = {2\over r} + {4\over 3\pi}r$ is minimized at
$r = r_* := \sqrt{3\pi/2}$, so
\begin{align}
  \label{eq:mstar0}
  f^* \leq f_0^* := \sqrt{32\over3\pi} \approx
  1.843, \qquad m_* := \pi r_*^2 = {3\pi^2\over 2}.
\end{align}
For $\mu > 0$, dilation gives
\begin{align}
  \label{eq:dil}
  {E_\infty(\mu\Omega)\over|\mu\Omega|} = {\mu^{-1}P(\Omega) +
  (4\pi)^{-1}\mu V(\Omega) \over |\Omega|} \geq \sqrt{Q(\Omega)\over\pi},
  \qquad Q(\Omega) := {P(\Omega)\,V(\Omega) \over |\Omega|^2},
\end{align}
with equality if and only if $\mu^2 = 4\pi P(\Omega)/V(\Omega)$. Hence
$f^* = \inf \sqrt{Q/\pi}$. Here $Q$ is invariant under dilations and
rigid motions, and $Q(B_{r}) = \frac{32}{3}$.  For $m>0$, write
$r_m := \sqrt{m/\pi}$ for the radius of a disk of area $m$. We also write
\begin{align}
  \label{eq:eBdef}
  e_B(m) := E_\infty\big(B_{r_m}\big) = 2\sqrt{\pi m} +
  {4 m^{3/2} \over 3\pi^{3/2}}
\end{align}
for the energy of the disk of area $m$, cf.\ \eqref{eq:EBR}.

\paragraph{The periodic problem.} Let $\Lambda=\Z a_1+\Z a_2$ be
the lattice generated by two linearly independent vectors
$a_1,a_2\in\R^2$. Its covolume is
$|\R^2/\Lambda|=|\det(a_1,a_2)|$.
We denote by $G_\Lambda$ the periodic Coulomb kernel
with uniform neutralizing background. It is the restriction to
$\{z=0\}$ of the solution $G_\Lambda(x,z)$ of
\begin{align}
  \label{eq:GT}
  -\Delta G_\Lambda = 4\pi\,\delta(z)\left(
  \sum_{p\in\Lambda}\delta_p(x) - {1\over|\R^2/\Lambda|} \right)
  \quad\text{in } \R^2\times\R, \qquad
  \lim_{|z|\to\infty}G_\Lambda(\cdot,z) = 0 . 
\end{align}
Equivalently, we have
\begin{align}
  \label{eq:GLamfour}
  G_\Lambda(x) = \frac{1}{|\R^2/\Lambda|}  
  \sum_{k\in\Lambda^*\setminus\{0\}} \frac{e^{2\pi i k\cdot x}}{|k|},  
\end{align}
where $\Lambda^*:=\{k\in\R^2 : k\cdot p\in\Z \text{ for all } p\in\Lambda\}$
is the dual lattice. This is the kernel used in \cite{ms:wigner}.

The kernel has mean zero on $\R^2/\Lambda$, and it is positive definite
on functions of zero mean. Near the origin,
\begin{align}
  \label{eq:RT}
  G_\Lambda(x) = {1\over|x|} + R_\Lambda(x),
\end{align}
where $R_\Lambda$ is smooth and even in a neighborhood of $0$. For
$\ell>0$,
\begin{align}
  \label{eq:scaling}
  G_{\ell\Lambda}(\ell x) = \ell^{-1}G_\Lambda(x), \qquad R_{\ell\Lambda}(\ell x)
  = \ell^{-1}R_\Lambda(x).
\end{align}

On $\R^2/\Lambda$, the zero-mean operator $(-\Delta)^{-1/2}$ has kernel
$\frac1{2\pi}G_\Lambda$. Hence, for a set of finite perimeter
$\Omega\subset\R^2/\Lambda$ and $\bar u := |\Omega|/|\R^2/\Lambda|$, the
energy of $u = \chi_\Omega$ as in \eqref{eq:EL} equals
\begin{align}
  \label{eq:ET}
  \cE_\Lambda(\Omega) := P(\Omega) + {1\over4\pi}\iint_{\Omega\times\Omega}
  G_\Lambda(x-y)\,dx\,dy .
\end{align}
For the torus $\T_L$, i.e., for the lattice
$\Lambda = L\Z\times\sqrt3L\Z$, we write $G_L$, $R_L$ and $|x|_L$ for
the corresponding kernel, its regular part and the torus distance,
respectively, and $E_L(\Omega)$ for the energy \eqref{eq:ET}, so that
$E_L(\Omega) = E_L(\chi_\Omega)$.

\paragraph{Scaling regime.} Fix a compatible $N$ (see the next
paragraph), and let $L_N := 3^{-1/4}N^{1/2}$, so that
$|\T_{L_N}| = N$.  For a prescribed volume fraction $\bar u\in(0,1)$,
we set
\begin{align}
  \label{eq:ell}
  \ell := \sqrt{\frac{m_*}{\bar u}}, \qquad
  L := \ell L_N, \qquad M := \bar u\,|\T_L| = N m_* .
\end{align}
Thus $\T_L=\ell\,\T_{L_N}$ has area $N\ell^2$, and the prescribed
mass $M$ is the total area of $N$ optimal droplets. For fixed $N$,
$\bar u\to0$ if and only if $L\to\infty$. Consider
\begin{align}
  \label{eq:min}
  \text{minimize } E_L(\Omega) \text{ among } \Omega
  \subset \T_L \text{ of finite perimeter with } |\Omega| = M .
\end{align}
Minimizers exist by the direct method, since $\T_L$ is compact,
the perimeter is lower semicontinuous, and the Coulombic term is
continuous in $L^1$.

Let $p_L:\R^2\to\T_L$ be the canonical projection. The
\emph{periodic extension} of a set $\Omega\subset\T_L$ is its full
preimage $p_L^{-1}(\Omega)$. For a connected set $\omega\subset\T_L$,
a \emph{lift} of $\omega$ is a connected component $\tilde\omega$ of
$p_L^{-1}(\omega)$ that $p_L$ maps bijectively onto $\omega$.
If such a lift exists, all other lifts are its translates by periods.

For a bounded set $\omega\subset\R^2$ of positive area we write
$x_\omega := |\omega|^{-1}\int_\omega x\,dx$ for its barycenter.  For
$\bar u$ sufficiently small, each connected component $\omega$ of a
minimizer of \eqref{eq:min} admits a bounded lift $\tilde\omega$ by
Lemma~\ref{l:regunif}. We define the barycenter of $\omega$ on
$\T_L$ by $x_\omega:=p_L(x_{\tilde\omega})$. This definition is
independent of the choice of lift, since the barycenters of any two
lifts differ by a period vector.

Heuristically, a minimizer should consist of droplets of area of order
one, each close to a set attaining $f^*$, at mutual distances of order
$\ell$. The leading term of the energy is then $f^*M = N m_* f^*$,
and the next term is the interaction energy of $N$ point charges of
mass $m_*$ at the droplet centers, which is of order
$\ell^{-1}$. The choice of $M$ in \eqref{eq:ell} makes the number
of droplets equal to $N$ to leading order, and the arrangement of the
droplets is then governed by the point-charge problem below.

\paragraph{Point charges.} For $N\in\N$ the torus $\T_{L_N}$, with
$L_N = 3^{-1/4}N^{1/2}$, has area $N$; in the notation of \cite{ms:wigner}
it is the torus $T^{\lambda_0}_N$ with $\lambda_0 = 1/\sqrt3$.
Depending on the context, we write $\{y_i\}$ to denote either the
$N$-tuple $(y_1,\dots,y_N)\in\T_{L_N}^N$ or the corresponding set of
$N$ distinct points in $\T_{L_N}$.
The Coulombic energy per particle of unit charges at these points in a
unit-density neutralizing background is \cite{ms:wigner}
\begin{align}
  \label{eq:w}
  w(\{y_i\}) := {1\over 2N}\Big(\sum_{i\neq j}G_{L_N}(y_i-y_j) +
  N R_{L_N}(0)\Big).
\end{align}
Let $\Lt$ denote the triangular lattice of covolume one. Its Coulombic
energy per particle is
\begin{align}
  \label{eq:wtriangle}
  w_\Lt := \tfrac12 R_\Lt(0) \approx -1.9605157893,
\end{align}
see \cite[(2.6), (3.34)--(3.35)]{ms:wigner}.

Call $N$ \emph{compatible} if some rotation
$\cR\Lt$ is $\T_{L_N}$-periodic. This holds if and only if
$N = 2(k^2 + kj + j^2)$ for some $k,j\in\Z$ \cite{ms:wigner}.

\begin{theorem}[Muratov--Simon \cite{ms:wigner}]
  \label{t:MS}
  For every $N$ and every configuration of $N$ distinct points
  $\{y_i\}\subset\T_{L_N}$, $w(\{y_i\}) \geq w_\Lt$. If $N$ is compatible, equality holds
  if and only if $\{y_i\} = (a + \cR\Lt)\cap\T_{L_N}$ for some $a$ and
  some compatible rotation $\cR$. There are finitely many such $\cR$,
  modulo $\pi/3$.
\end{theorem}

For a compatible rotation $\cR$, let $\{y_i^\cR\}_{i=1}^N$
be an enumeration of $(\cR\Lt)\cap\T_{L_N}$. By Theorem~\ref{t:MS},
$\{y_i^\cR\}$ minimizes $w$. The function $w$ is smooth near $\{y_i^\cR\}$ and
invariant under simultaneous translations of all the points. Thus,
for a displacement $\zeta=\{\zeta_i\}_{i=1}^N\in(\R^2)^N$, we have
$D^2w(\{y_i^\cR\})[\zeta,\zeta]=0$ whenever all $\zeta_i$ are equal.

\begin{definition}
  \label{d:ND}
  Let $N$ be compatible. We say that \emph{$(\mathrm{ND}_N)$ holds} if
  for every compatible rotation $\cR$,
  \begin{align}
    D^2w(\{y_i^\cR\})[\zeta,\zeta] > 0 \quad\text{for all }
    \zeta\in(\R^2)^N\setminus\{0\} \text{ with } \textstyle\sum_{i=1}^N
    \zeta_i = 0 .
  \end{align}
\end{definition}

Since $w$ is invariant under permutations of the points, this does not
depend on the enumeration. Let $d_\Lt := 1 / \sqrt[4]{12}$ be half the
nearest-neighbor distance of $\Lt$, and let $\mathcal T$ be its
triangulation by equilateral triangles of side $2d_\Lt$. For a
compatible rotation $\cR$, let $\mathcal E_\cR$ be the set of edges of
$\cR\mathcal T$ modulo the periods of $\T_{L_N}$. There are $3N$ such
edges, three per site if we orient them in three fixed directions
separated by $\pi/3$. For each $e\in\mathcal E_\cR$, choose a
representative $(p,q)$ in the planar triangulation $\cR\mathcal T$,
oriented from $p$ to $q$, and put
\begin{align}
  \label{eq:edge}
  n_e := {q-p\over 2d_\Lt}, \qquad
  \delta_e\zeta := \zeta_j-\zeta_i
  \quad\text{if } p\equiv y_i^\cR,\quad q\equiv y_j^\cR
  \pmod{\Lambda_N},
\end{align}
where $\Lambda_N:=L_N\Z\times\sqrt3 L_N\Z$ is the period lattice.
We count edges with their multiplicities, even when their endpoints
coincide modulo periods.

\paragraph{Point-charge inputs.}
We take Theorem~\ref{t:MS} and the local quadratic estimate for the
calibration deficit in \cite[Remark~3.11]{ms:wigner} as given.  Both
are announced in \cite{ms:wigner} with computer-assisted proofs to
appear soon. Theorem~\ref{t:main} uses only the first input. We
explain in Section~\ref{sec:ND} how the second gives
Theorem~\ref{t:ND}.  The whole-plane results, Theorems~\ref{t:A}
and~\ref{t:B}, are independent of both inputs.

\section{Statement of the main results}
\label{sec-main}

\subsection{The whole-plane problem}

\begin{theorem}
  \label{t:A}
  Every set $\Omega\subset\R^2$ of finite perimeter with
  $0<|\Omega|<\infty$ satisfies
  \begin{align}
    \label{eq:PV}
    P(\Omega)\,V(\Omega) \geq \frac{32}{3}\,|\Omega|^2,
  \end{align}
  with equality if and only if $\Omega$ is a disk, up to a null set.
  Equivalently, $f^* = f_0^*$, and the infimum in \eqref{eq:fstar} is
  attained exactly by disks of area $m_*$.
\end{theorem}

\begin{theorem}
  \label{t:B}
  For $0 < m \leq m_{c1}$, the disk of area $m$ is the unique minimizer
  of \eqref{eq:var}, up to translations and null sets. For
  $m > m_{c1}$, problem \eqref{eq:var} has no minimizer.
\end{theorem}

\begin{corollary}
  \label{c:masses}
  In the notation above, $m_0 = m_1 = m_2 = m_{c1}$.
\end{corollary}

Existence for $m \leq m_{c1}$ is due to Frank and Nam \cite{frank21};
Theorem~\ref{t:B} adds that the minimizers are disks and that there are
none beyond $m_{c1}$. The proof of Theorem~\ref{t:B} uses
Theorem~\ref{t:A}, and both rest on the estimate of
Proposition~\ref{p:affine} below.

\begin{Remark}
  \label{r:AB}
  Besides classical facts, the proofs of Theorems~\ref{t:A}
  and~\ref{t:B} use the regularity and connectedness of minimizers
  \cite{km:cpam13}. We use the decomposition into generalized
  minimizers \cite{np21} only to prove the existence of an optimal
  set in Theorem~\ref{t:A}. The bound $m\leq4\pi^2$ follows in
  Lemma~\ref{l:cut} by adapting the cutting argument of
  \cite{frank16} to the plane (see also \cite[Lemma~7]{frank21}).
  We also use existence up to $m_{c1}$ \cite[Theorem~1]{frank21}
  and the parallel-curve
  inequalities of Fiala--Hartman \cite{fiala41,hartman64} and Sz.-Nagy
  \cite{nagy59}. The Euler--Lagrange equation is not used.
  The proof of Theorem~\ref{t:A} uses $\Xi < V(B)/(2\pi) = 8/3$.
  Theorem~\ref{t:B} requires the stronger bound $\Xi < 8/(3\sqrt2)$,
  where the margin is less than $1\%$ ($1.8696$ versus $1.8856$).
  That this inequality holds at all reflects
  how sharp the transplanted trial potential is for perturbations of
  the disk.
\end{Remark}

\subsection{Droplets on a torus}

For $\rho\in C(\mathbb S^1)$ with $\|\rho\|_{C^0}<1$, we define
the radial perturbation of the unit disk $B$ by
\begin{align}
  \label{eq:deformed-disk}
  D_\rho := \big\{r\xi : \xi\in\mathbb S^1,\quad
  0\leq r < 1+\rho(\xi)\big\}.
\end{align}
Thus $D_0=B$, and for $r>0$, $r D_\rho$ is a radial perturbation of $B_r$.
On $\T_L$ we understand $x+r D_\rho$ modulo the periods of the torus.

\begin{theorem}
  \label{t:main}
  Let $N$ be compatible, let $\ell$, $L$ and $M$ be as in
  \eqref{eq:ell}, and let $\Omega_{\bar u}$ minimize \eqref{eq:min}.
  There exist
  $\bar u_0 = \bar u_0(N) > 0$ and $C = C(N) > 0$ such that for
  $0 < \bar u \leq \bar u_0$ the following hold.
  \begin{enumerate}
  \item[(i)] \emph{Droplets.} Up to a null set, $\Omega_{\bar u}$ is an
    open set with
    boundary of class $C^{2,\beta}$ for every $\beta<1$, and it has
    exactly $N$ connected components
    $\Omega_1,\dots,\Omega_N$, and $\big||\Omega_i| - m_*\big| \leq
    C\bar u^{1/2}$ for each $i$. Moreover, if $x_i$ is the barycenter of
    $\Omega_i$, then
    \begin{align}
      \Omega_i = x_i + r_* D_{\rho_i}, \qquad
      \max_{1\leq i\leq N}
      \|\rho_i\|_{C^{2,\alpha}}\to0 \quad\text{as } \bar u\to0,
    \end{align}
    for every $\alpha\in(0,1)$.
  \item[(ii)] \emph{Lattice.} Let $x_i$ be the barycenter of $\Omega_i$
    and $y_i := x_i/\ell \in \T_{L_N}$. Then there exist
    $a\in\T_{L_N}$ and a compatible rotation $\cR$ such that
    \begin{align}
      d_H\big(\{y_i\},(a+\cR\Lt)\cap\T_{L_N}\big)\to0
      \qquad\text{as } \bar u\to0,
    \end{align}
    where $d_H$ denotes the Hausdorff distance on $\T_{L_N}$. Moreover,
    $\min_{i\neq j}|y_i - y_j|_{L_N} \geq c(N) > 0$.
  \item[(iii)] \emph{Energy.} With $w_\Lt < 0$ as in \eqref{eq:wtriangle},
    \begin{align}
      \label{eq:expansion}
      \min E_L = N e_B(m_*) + {N m_*^2\over2\pi}\,w_\Lt\,\ell^{-1}
      + O(\ell^{-2}).
    \end{align}
    Equivalently, the minimal energy per unit area is
    $f^*\,\bar u + \frac{\sqrt{m_*}}{2\pi}\,w_\Lt\,\bar u^{3/2} +
    O(\bar u^2)$.
  \end{enumerate}
\end{theorem}

\begin{Remark}
  \label{r:inputs}
  In the proof of Theorem~\ref{t:main}, Theorem~\ref{t:A} enters
  twice. It identifies the leading-order energy $f^*M$, attained by the
  test configuration, and through its equality case it identifies the
  droplets (Lemma~\ref{l:circles}). Theorem~\ref{t:B} provides the
  convexity of the energy in the mass, which controls the mass
  fluctuations of the droplets. Theorem~\ref{t:MS} is used only through
  the universal lower bound $w\geq w_\Lt$ and the uniqueness of its
  minimizers on compatible tori. The regularity of minimizers enters
  through a curvature bound that is uniform in $\bar u$
  (Lemma~\ref{l:regunif}). It excludes small components and upgrades
  $L^1$ closeness to $C^{2,\alpha}$ closeness.
\end{Remark}

In other words, for fixed compatible $N$ and $L$ as in
\eqref{eq:ell}, minimizers are, to leading order as $\bar u\to0$,
triangular lattices of disks of radius $r_* = \sqrt{3\pi/2}$. By
Theorem~\ref{t:A}, the disk of this radius minimizes the energy
per unit mass among all sets.

The regime $\bar u\to0$ with a bounded number of droplets of size
of order one is related to the small volume fraction limit studied
by Choksi and Peletier \cite{choksi10,choksi11}. For decomposition
and separation estimates in the three-dimensional Coulomb problem,
see also \cite{frank26}. Regimes in which the number of droplets
diverges were studied in \cite{m:cmp10,gms:arma13,gms:arma14} for
the screened two-dimensional problem and in \cite{kmn:cmp16} for
the three-dimensional periodic problem. Here we identify both the
limiting droplet shape and mass (Theorems~\ref{t:A} and~\ref{t:B})
and the limiting arrangement of the droplets (Theorem~\ref{t:MS}).

\subsection{Exact crystallization}

Theorem~\ref{t:main} describes minimizers to leading order only. When
the minimum of the point-charge problem is nondegenerate in the sense
of Definition~\ref{d:ND}, the description becomes exact for $\bar u$
small. We first show that this is always the case.

\begin{theorem}[Nondegeneracy of the triangular lattice]
  \label{t:ND}
  There is a universal $c>0$ such that for every compatible $N$,
  every compatible rotation $\cR$ and every $\zeta\in(\R^2)^N$,
  \begin{align}
    \label{eq:NDbound}
    D^2w(\{y_i^\cR\})[\zeta,\zeta] \geq {c\over N}
    \sum_{e\in\mathcal E_\cR}|\delta_e\zeta|^2 .
  \end{align}
  In particular, $(\mathrm{ND}_N)$ holds for every compatible $N$.
\end{theorem}

On the subspace $\sum_i\zeta_i=0$, combining \eqref{eq:NDbound}
with the discrete Poincar\'e inequality \eqref{eq:discretePoincare}
proved in Step~3 of Section~\ref{sec:ND} gives
$D^2w(\{y_i^\cR\})[\zeta,\zeta]\geq cN^{-2}|\zeta|^2$ for a universal
constant $c>0$.

For a compatible $\cR$, let $\Lambda_\cR := \ell\,\cR\Lt$, and let
$\mathcal G_\cR$ be the group of the twelve orthogonal maps of $\R^2$
that preserve $\cR\Lt$: the rotations by multiples of $\pi/3$ and six
reflections. Since $\Lambda_\cR$ contains the periods of
$\T_L$, every $\Lambda_\cR$-periodic subset of $\R^2$ defines a
subset of $\T_L$.

\begin{theorem}[Exact crystallization]
  \label{t:exact}
  Let $N$ be compatible, and fix $\alpha\in(0,1)$. Let $\ell$, $L$
  and $M$ be as in \eqref{eq:ell}. There exist
  $\bar u_1 = \bar u_1(N,\alpha) > 0$ and $C = C(N,\alpha) > 0$ such that
  for $0 < \bar u\leq\bar u_1$ the following hold.
  \begin{enumerate}
  \item[(i)] For every compatible $\cR$ there is a bounded open set
    $D_\cR = D_{\cR,\bar u}\subset\R^2$ such that
    \begin{align}
      \Omega^*_\cR := \bigcup_{p\in\Lambda_\cR}\big(p + D_\cR\big)
    \end{align}
    is a minimizer of \eqref{eq:min}. The set $D_\cR$ has area
    $m_*$ and barycenter $0$ and is invariant under $\mathcal G_\cR$.
    For some $\rho\in C^{2,\alpha}(\mathbb S^1)$ we have
    \begin{align}
      D_\cR = r_* D_\rho, \qquad
      \|\rho\|_{C^{2,\alpha}} \leq C\,\bar u^{7/2}.
    \end{align}
    Moreover $D_{\cR'} = \cR'\cR^{-1}D_\cR$ for compatible $\cR$,
    $\cR'$.
  \item[(ii)] Every minimizer of \eqref{eq:min} is, up to a null set,
    a translate of $\Omega^*_\cR$ for some compatible $\cR$.
  \end{enumerate}
\end{theorem}

Thus, for $\bar u$ small, the minimizers are exactly the triangular
Bravais lattices of $N$ identical droplets. Each droplet has area
$m_*$ and the hexagonal symmetry of the lattice, and it differs from
the disk of radius $r_*$ by $O(\bar u^{7/2})$ in $C^{2,\alpha}$. The
exponent reflects the fact that, by the hexagonal symmetry, the field
of the other droplets is isotropic about each lattice site up to terms
of degree six. See Step~3 of the proof in Section~\ref{sec:exact}.

A diagonal argument allows the number of droplets to grow
sufficiently slowly as $\bar u\to0$.

\begin{corollary}[Exact crystallization in slowly growing boxes]
  \label{c:growingexact}
  There is a function $\bar N(\bar u)\to\infty$ as $\bar u\to0$ such
  that for every fixed $\alpha\in(0,1)$ and all sufficiently small
  $\bar u>0$, the conclusions of Theorem~\ref{t:exact} hold for all
  compatible $N\leq\bar N(\bar u)$, with $L$ and $M$ given by
  \eqref{eq:ell}. Moreover, $\|\rho\|_{C^{2,\alpha}}\to0$ as
  $\bar u\to0$ uniformly over these $N$ and all compatible rotations
  $\cR$.  In particular, for every sufficiently small $\bar u$ one can
  choose a compatible $N=N(\bar u)$ so that every minimizer is a
  triangular Bravais lattice of $N$ identical droplets and both $N$
  and $L/\ell=L_N$ tend to infinity as $\bar u\to0$.
\end{corollary}

\begin{Remark}[Phonons of the Wigner crystal]
  \label{r:ND}
  Theorem~\ref{t:ND} yields a lower bound for both branches of the
  phonon spectrum computed in \cite{bonsall77}. Write
  $\Lambda=\cR\Lt$, $W(x)=|x|^{-1}$ and use the Fourier convention of
  \eqref{eq:GLamfour}.  The dynamical matrix
  \begin{align}
    \label{eq:dyn}
    \mathfrak D(k):=\sum_{p\in\Lambda\setminus\{0\}}
    \big(1-\cos(2\pi k\cdot p)\big)D^2W(p)
  \end{align}
  satisfies $\mathfrak D(k)\geq c|k|^2 I$ throughout the first
  Brillouin zone, the Voronoi cell of $0$ in $\Lambda^*$. In
  particular, both eigenvalues are positive for every $k\neq0$ in this
  cell. We give the argument in Section~\ref{sec:ND}.
\end{Remark}

\subsection{Mass mismatch}

Theorems~\ref{t:main} and~\ref{t:exact} assume that the total mass is
exactly $N$ times the optimal droplet mass $m_*$. We now allow a
mismatch. Recall that $L_N=3^{-1/4}\sqrt N$. For $m>0$ and
$\bar u\in(0,1)$ we set
\begin{align}
  \label{eq:ellm}
  \ell := \sqrt{\frac{m}{\bar u}}, \qquad
  L := \ell L_N, \qquad M := \bar u\,|\T_L| = Nm,
\end{align}
and consider \eqref{eq:min} with this $M$. For $m = m_*$ this is the
setting of \eqref{eq:ell}. Which number of droplets is preferred is
decided at leading order by the following splitting problem. For
$M > 0$ let
\begin{align}
  \label{eq:split1d}
  \bar e(M) := \inf\Big\{\sum_{j=1}^Ke_B(m_j) : K\in\N,\ m_j\in(0,m_{c1}],\
  \sum_{j=1}^K m_j = M\Big\}.
\end{align}

\begin{definition}
  \label{d:window}
  For $N\in\N$, let $W_N$ be the set of all $m>0$ for which the
  infimum $\bar e(Nm)$ is attained uniquely by $K=N$ and
  $m_1=\cdots=m_N=m$.
\end{definition}

In other words, for $m\in W_N$ the cheapest way to split the mass $Nm$
into disks that are infinitely far apart is into $N$ equal disks. By
Lemma~\ref{l:window}, for $N\geq2$,
\begin{align}
  \label{eq:WN}
  W_N = \big(m_N^-,m_N^+\big)\subset(\pi^2/2,m_{c1}), \qquad
  m_N^\pm := m_*\sqrt{1\pm N^{-1}}.
\end{align}

\begin{theorem}[Mass mismatch]
  \label{t:mismatch}
  Let $N$ be compatible and $m\in W_N$, and consider \eqref{eq:min} with
  $\ell$, $L$ and $M$ as in \eqref{eq:ellm}. Set $r_m:=\sqrt{m/\pi}$.
  \begin{enumerate}
  \item[(i)] The conclusions of
    Theorem~\ref{t:main}(i)--(ii) hold with $m_*$ and $r_*$ replaced
    by $m$ and $r_m$, with constants depending on $N$ and $m$. Moreover,
    \begin{align}
      \label{eq:expansionm}
      \min E_L = N e_B(m) + {Nm^2\over2\pi}\,w_\Lt\,\ell^{-1} +
      O(\ell^{-2}),
    \end{align}
    and the minimal energy per unit area is
    $\frac{e_B(m)}{m}\,\bar u + \frac{\sqrt m}{2\pi}\,w_\Lt\,\bar u^{3/2}
    + O(\bar u^2)$.
  \item[(ii)] The conclusions of
    Theorem~\ref{t:exact} hold with $m_*$ and $r_*$ replaced by $m$
    and $r_m$, with constants depending on $N$, $m$ and $\alpha$.
  \end{enumerate}
  Both conclusions hold uniformly for $m$ in any compact subinterval
  of $W_N$, with the constants and the smallness threshold for $\bar u$
  chosen independently of $m$ in that subinterval.
\end{theorem}

For $m = m_*\in W_N$, Theorem~\ref{t:mismatch} reduces to
Theorems~\ref{t:main} and~\ref{t:exact}. When $m\neq m_*$, the leading
term $Ne_B(m)$ exceeds $f^*M$, and each droplet has the prescribed
mass $m=M/N$.  Note that at $m=m_N^\pm$ the splittings into $N$ and
$N\pm1$ equal disks have the same cost in \eqref{eq:split1d}, and by
\eqref{eq:WN},
\begin{align}
  \frac{m_N^+-m_N^-}{m_*}
  = \frac1N + \frac1{8N^3} + O(N^{-5})
  \qquad\text{as } N\to\infty .
\end{align}
Thus the relative width of the window for the mean droplet mass
is asymptotic to $1/N$.

To see when the interaction might affect the droplet count, fix
$M=Nm_*$ and consider $K$ equal droplets of mass $m=M/K$.
Assuming triangular order and treating $K$ as a continuous variable,
we retain only the first two terms in \eqref{eq:expansionm} per
unit mass. By \eqref{eq:eBdef}, the resulting expression
$\frac{e_B(m)}{m}+\frac{w_\Lt}{2\pi}\sqrt{m\bar u}$
is minimized for small $\bar u$ at
\begin{align}
  \frac{K}{N}=\frac{m_*}{m}
  =1+\frac{3\sqrt\pi}{8}w_\Lt\sqrt{\bar u}
  \approx 1-1.3031\sqrt{\bar u}.
\end{align}
Thus the predicted decrease in the droplet count is of order one
or larger when $\bar u\gtrsim N^{-2}$. Equivalently, the relative
shift in the preferred mass is then comparable to or larger than
the relative width of $W_N$. This motivates the bound $N<\bar u^{-1/2}$
in the following corollary.

\begin{corollary}[Exact crystallization over intervals of box sizes]
  \label{c:boxsizes}
  For a compatible $N\geq2$ and $\eta\in(0,1)$, there exists
  $\bar u_0=\bar u_0(N,\eta)>0$ such that for every
  $0<\bar u\leq\bar u_0$ the following holds. Set
  \begin{align}
    \label{eq:boxsizes}
    L_* := L_N\sqrt{\frac{m_*}{\bar u}}, \qquad
    L_\pm := L_*\left(1\pm\frac{1-\eta}{N}\right)^{1/4}.
  \end{align}
  For every $L\in[L_-,L_+]$, every minimizer of \eqref{eq:min} with
  $M=\bar u|\T_L|$ consists, up to a null set, of exactly $N$ identical
  droplets of area $\sqrt3\,\bar u L^2/N$. The periodic extension
  of their union is invariant under translations by the triangular
  lattice $(L/L_N)\cR\Lt$ for some compatible rotation $\cR$.

  Moreover, for fixed $\eta$ and every sufficiently small $\bar u$,
  one can choose a compatible $N=N(\bar u)<\bar u^{-1/2}$ so that
  the above conclusion holds throughout $[L_-,L_+]$ and, as $\bar u\to0$,
  \begin{align}
    N(\bar u)\to\infty,\qquad L_+-L_-\to\infty,\qquad
    \frac{L_+-L_-}{L_*}\sim\frac{1-\eta}{2N(\bar u)}\to0.
  \end{align}
\end{corollary}

\begin{figure}[!htb]
  \centering
  \includegraphics[width=\linewidth]{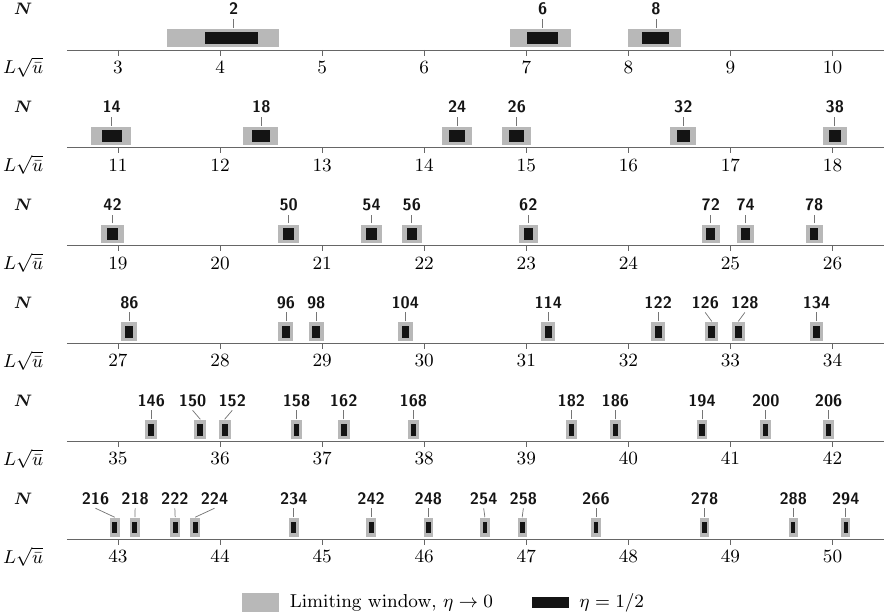}
  \caption{Intervals of box sizes for exact crystallization (in units
    of $\bar u^{-1/2} \gg 1$) for the first $50$ compatible droplet
    counts $N$ (above the bars). The dark bars show
    \eqref{eq:boxsizes} for $\eta=1/2$ and the light bars show the
    limiting intervals as $\eta \to 0$.}
  \label{fig:intervals}
\end{figure}

On the scale $L\sqrt{\bar u}$ the intervals in \eqref{eq:boxsizes} are
independent of $\bar u$ (Figure~\ref{fig:intervals}). As $\eta \to 0$,
the right endpoint for $N$ tends to the same limit as the left
endpoint for $N+1$. Yet gaps remain, since every compatible $N$ is
even, and some even values (for example $N=4,10,12$) are incompatible.
For the first $50$ compatible values of $N$, the limiting
intervals cover about $20\%$ of the span from the leftmost to the
rightmost endpoint, and those for $\eta=1/2$ cover about $10\%$ of the
same span. Corollary~\ref{c:boxsizes} leaves open whether the droplets
form a Bravais lattice in the gaps. For the corresponding point-charge
problem with $N=9$, numerical minimization using Ewald summation gives
a configuration with $w\approx-1.943899$, below the lowest value
$w\approx-1.940062$ among the $13$ Bravais configurations up to
translation.

\subsection{Outline of the proofs}

The starting point is the Fenchel--Legendre duality for the Dirichlet
energy,
\begin{align}
  \label{eq:duality0}
  V(\Omega) = \sup_{v\in\mathring{H}^1(\R^3)}\left\{2\int_\Omega v(x,0)\,dx - {1\over4\pi}
  \int_{\R^3}|\nabla v|^2\,dX\right\}.
\end{align}
As trial function we take the potential $U$ of the unit disk $B$, with
the radial coordinate replaced by one minus the signed distance to the
outer boundary of $\Omega$. Inside, the profile stops at distance one
from the boundary and is continued by its value on the axis. With
$a(r)$ and $b(r)$ the vertical integrals of $U_r^2$ and $U_z^2$, the
trial functional becomes a one-dimensional integral against the
lengths of the parallel curves of $\Omega$. The weight is the
\emph{disk profile}
\begin{align}
  F(r) = 2\chi_{[0,1)}(r)\,U(r,0) - {a(r)+b(r) \over 4\pi}.
\end{align}
Lemma~\ref{l:profile} shows, using only the equation satisfied by $U$,
that $F \leq \pi^2$ on $[0,1)$ with equality at $r=0$, that $F \leq 0$
on $[1,\infty)$, and that $\int_0^\infty F(r) \, dr = 8$. Combined
with the Steiner-type inequalities of Fiala--Hartman and Sz.-Nagy
for inner and outer parallel curves, respectively, this gives the
affine estimate \eqref{eq:affine}:
\begin{align}
  V(\Omega)\geq V(B)+\pi^2(|\Omega_0|-\pi)-(\pi^2-8)(L-2\pi)-4\pi h ,
\end{align}
where $\Omega_0$ is $\Omega$ with its holes filled, $L$ is the length of the
outer boundary, and $h:=|\Omega_0|-|\Omega|$ is the total area of the
holes. Everything else is elementary.
\begin{itemize}
\item For Theorem~\ref{t:A}, we rescale an optimal set so that its
  perimeter is twice its area. Since $\frac{32}{3}>\pi^2$, the estimate
  \eqref{eq:affine} then contradicts $Q\leq\frac{32}{3}$ unless the
  set is a disk.
\item For Theorem~\ref{t:B}, Theorem~\ref{t:A} bounds the perimeter of a
  fixed-mass minimizer. Estimate \eqref{eq:affine}, applied to a
  putative nondisk minimizer at two suitable scales and combined with
  its connectedness and this perimeter bound, gives an energy strictly
  above the smaller of the one-disk energy and the limiting energy of
  two disks of half the area. This excludes every nondisk minimizer and uses
  $\pi^2 - 8 < 8/(3\sqrt2)$.
\item For Theorem~\ref{t:main}, the test configuration of $N$ optimal
  disks at the points of a triangular lattice bounds the energy from
  above by $f^*M + O(\ell^{-1})$. By Theorem~\ref{t:A}, each component
  then has energy deficit $E_\infty - f^*|\cdot| \geq 0$, and the deficits and
  the mutual interactions add up to $O(\ell^{-1})$. A curvature bound
  for minimizers, uniform in $\bar u$, excludes small components.
  Compactness and the equality case of Theorem~\ref{t:A} then give
  exactly $N$ components, $C^{2,\alpha}$-close to optimal disks, at
  mutual distances of order $\ell$. A multipole expansion reduces
  the energy to that of point charges with masses $m_* + \delta_i$.
  The convexity of $e_B$, available through Theorem~\ref{t:B},
  controls the $\delta_i$, and Theorem~\ref{t:MS} identifies the
  limiting arrangement.
\item For Theorem~\ref{t:exact}, the proof of Theorem~\ref{t:B} gives,
  without change, the inequality $E_\infty(\Omega) - e_B(m) \geq
  \big(1 - {\Xi\over 4\pi^2}m\big)\big(P(\Omega) - 2\sqrt{\pi m}\big)$ for bounded connected
  open sets $\Omega$ with $C^2$ boundary, $0<m=|\Omega|<4\pi^2/\Xi$
  and $P(\Omega)<4\sqrt{\pi m}$ (Lemma~\ref{l:stab}). This makes the
  disk of area $m_*$ strictly stable under area-preserving perturbations.
  Strict convexity of $e_B$ near $m_*$ also controls transfers of mass
  between droplets.
  We center each droplet at its geometric median and use the squared
  radial function, so both the centering and total area constraints
  are linear. After removing common translations, $(\mathrm{ND}_N)$
  gives control of the center displacements to order $\ell^{-1}$.
  The mixed terms are also of order $\ell^{-1}$ and can be absorbed
  by the two bounds. This gives joint strict convexity in the centers
  and shapes (Lemma~\ref{l:jointconvex}). Since lattice translations
  permute the sites transitively, local uniqueness forces all droplets
  to have the same shape and their centers to lie on the lattice.
\item For Theorem~\ref{t:ND}, the local estimate of
  \cite[Remark~3.11]{ms:wigner} controls the changes in the lengths
  of the nearest-neighbor bonds. A periodic Korn inequality on the
  affine interpolation of the displacement then controls the full
  differences of neighboring displacements. The resulting bound is
  uniform in the period cell after multiplication by $N$.
\end{itemize}

In his proof of the minimality of balls for small masses in three
dimensions, Julin \cite[(2.4)--(2.5)]{julin14} obtains an estimate
equivalent to testing the corresponding duality formula with the
potential of the unit ball. For the present kernel the gradient of the
disk potential is logarithmically singular at the edge of the disk. A
fixed-disk trial function therefore loses a factor $|\log \eps|$ on
boundary perturbations of amplitude $\eps$. Transplanting the profile
along the distance function places the singularity on the boundary of
the competitor, which removes this loss.

In the proofs of Theorems~\ref{t:A} and~\ref{t:B}, holes are handled
by the term $-4\pi h$ in \eqref{eq:affine}, which only uses the bound
$U(r,0)\leq2\pi$, together with the isoperimetric inequality. Hole
perimeter is credited with the weight $\Xi$, while hole area costs
at most $4\pi - \pi^2$ per unit area.

\section{The disk profile}
\label{sec-profile}

Let
\begin{align}
  \label{eq:U}
  U(r,z) := \int_B {dy \over \sqrt{|r e_1 - y|^2 + z^2}}, \qquad u(r) :=
  U(r,0), \qquad r \geq 0,\ z \in \R,
\end{align}
so that $U(|x|,z)$ is the potential in $\R^3$ of the uniform unit
charge density on $B\times\{0\}$. It solves
\begin{align}
  \label{eq:Ueq}
  U_{rr} + {1\over r}U_r + U_{zz} = -4\pi\,\chi_{[0,1)}(r)\,\delta_0(z)
\end{align}
in the sense of distributions. It is smooth in each closed half-space
$\{\pm z \geq 0\}$ away from the edge circle $\{r = 1, z = 0\}$, and
$U_z(r,0^\pm) = \mp 2\pi\,\chi_{[0,1)}(r)$ for $r \neq 1$.  Note that
for $z\ne 0$ the potential $U$ admits an explicit representation in
terms of elliptic integrals. Setting $d:=\sqrt{(1+r)^2+z^2}$,
$m:=4r/d^2$ and $n:=(1+r)^2/d^2$ and changing the characteristic from
$m/n$ to $n$ in the formula of Bochko and Silagadze
\cite[Eq. (54)]{bochko20}, we obtain
\begin{align}
  \label{eq:Uelliptic}
  U(r,z) = 2d\left[E(m) + \frac{1-r}{1+r}
  \big(K(m)-(1-n)\Pi(n,m)\big)\right] - \pi|z|,
\end{align}
where $K(m)$, $E(m)$ and $\Pi(n,m)$ are the complete elliptic
integrals of the first, second and third kinds, respectively, with
parameter $m$ \cite[Chapter~17]{abramowitz}.

\begin{lemma}[Disk potential]
  \label{l:values}
  The function $U(r,z)$ is strictly decreasing in each of $r$ and
  $|z|$. Moreover, $u(0) = 2\pi$, $u(1) = 4$, and
  $V(B) = {16\pi \over 3}$.  In particular,
  $0 < U(r,z) \leq u(r) \leq u(0)$ for all $r\geq 0$ and $z\in\R$.
\end{lemma}

\begin{proof}
  Strict monotonicity in $|z|$ follows from the monotonicity of the
  integrand. For $0\leq r_1<r_2$, let $\sigma$ be reflection across
  the perpendicular bisector of $r_1 e_1$ and $r_2 e_1$. By symmetry,
  $B\cap\sigma(B)$ contributes equally to $U(r_1,z)$ and $U(r_2,z)$.
  The remaining set $B\setminus\sigma(B)$ has positive area.  Every
  point of this set lies on the same side of the bisector as the
  origin and is therefore closer to $r_1 e_1$ than to $r_2 e_1$. Thus
  $U(r_1,z)>U(r_2,z)$.

  We have $u(0) = \int_B |y|^{-1}dy = 2\pi$. For $u(1)$, use polar
  coordinates $(\rho,\theta)$ centered at $e_1$: the disk is
  $\{\rho < 2|\cos\theta|,\ \cos\theta < 0\}$, so $u(1) =
  \int_{\pi/2}^{3\pi/2} 2|\cos\theta|\,d\theta = 4$. Finally, setting
  $\xi=x-y$ and using Fubini's theorem followed by polar coordinates,
  we obtain
  \begin{align}
    V(B) = \int_{\R^2}{|B\cap(B+\xi)|\over|\xi|}\,d\xi = 2\pi\int_0^2
    \varphi(t)\,dt, \qquad \varphi(t) := |B \cap (B + t e_1)| .
  \end{align}
  Slicing the overlap perpendicular to $e_1$ and using symmetry
  about the line $x_1=t/2$, we obtain
  \begin{align}
    \varphi(t) = 4\int_{t/2}^1 \sqrt{1-s^2}\,ds, \qquad 0\leq t\leq 2.
  \end{align}
  Hence, by Fubini's theorem,
  \begin{align}
    \int_0^2\varphi(t)\,dt
    &= 4\int_0^2\int_{t/2}^1 \sqrt{1-s^2}\,ds\,dt
     = 8\int_0^1 s\sqrt{1-s^2}\,ds = \frac{8}{3}.
  \end{align}
\end{proof}

\begin{lemma}[Bounds on the field]
  \label{l:field}
  For all $(r,z)$ with $z \neq 0$:
  \begin{enumerate}
  \item[(i)] $|U_z(r,z)| \leq 2\pi$;
  \item[(ii)] $|\nabla U(r,z)| \leq \pi/\big((r-1)_+^2 + z^2\big)$;
  \item[(iii)] $|U_r(r,z)| \leq C\big(1 + |\log|z||\big)$ for
    $0 \leq r \leq 2$, $0 < |z| < 1$, with a universal constant $C>0$.
  \end{enumerate}
\end{lemma}

\begin{proof}
  \begin{enumerate}
  \item[(i)] $|U_z(r,z)| = \int_B |z|\,(|r e_1-y|^2+z^2)^{-3/2}dy
    \leq 2\pi |z|\int_0^\infty \rho\,(\rho^2+z^2)^{-3/2}d\rho = 2\pi$.
  \item[(ii)]
    $|\nabla U| \leq \int_B (|r e_1-y|^2 + z^2)^{-1}dy \leq |B| /
    \mathrm{dist}^2((r e_1,z), B\times\{0\})$.
  \item[(iii)] By the divergence theorem in $y$,
    \begin{align}
      \nabla_x \int_B (|x-y|^2+z^2)^{-1/2}dy = -\int_{\partial B}
      \nu_y\,(|x-y|^2 + z^2)^{-1/2}\,d\mathcal H^1_y,
    \end{align}
    and $\int_{\partial B}(|x-y|^2+z^2)^{-1/2}d\mathcal H^1_y \leq
    C(1 + |\log|z||)$ for $|x| \leq 2$. \qedhere
  \end{enumerate}
\end{proof}

\begin{figure}[t]
  \centering
  \includegraphics[width=\linewidth]{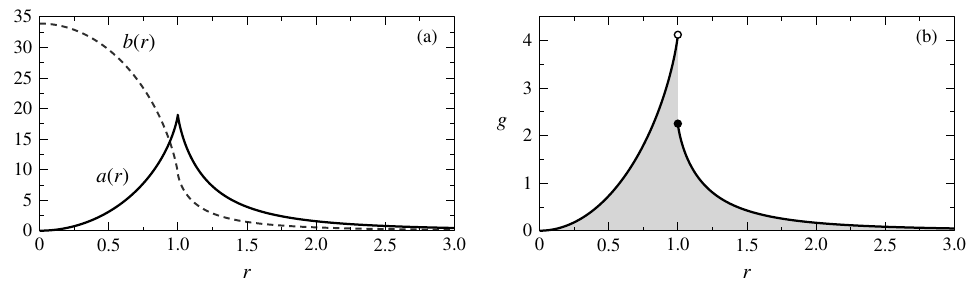}
  \caption{(a) The functions $a(r)$ (solid) and $b(r)$ (dashed) in
    \eqref{eq:ab}. (b) The function $g(r)$ in \eqref{eq:Fg}. The open and
    filled circles indicate $g(1^-)$ and $g(1)$, respectively.}
  \label{fig:disk-profiles}
\end{figure}

Define, for $r \geq 0$,
\begin{align}
  \label{eq:ab}
  a(r) := \int_\R U_r^2(r, z)\,dz, \qquad b(r) := \int_\R
  U_z^2(r, z)\,dz,
\end{align}
and
\begin{align}
  \label{eq:Fg}
  F(r) := 2\,\chi_{[0,1)}(r)\,u(r) - {a(r)+b(r)\over 4\pi}, \qquad g(r)
  := \pi^2\,\chi_{[0,1)}(r) - F(r).
\end{align}
Figure~\ref{fig:disk-profiles} shows the functions $a(r)$, $b(r)$ and
$g(r)$ evaluated numerically. From this figure one can see that $a$
and $b$ are continuous at $r=1$ and that $g$ remains nonnegative on
$[0,\infty)$ despite its downward jump at $r = 1$. The following lemma
confirms these observations and shows that the area under the graph of
$g$ equals the size of the jump, $g(1^-)-g(1^+)=\Xi$.

\begin{lemma}[Disk profile]
  \label{l:profile}
  The functions $a$, $b$ are finite and continuous on $[0,\infty)$,
  with $a(r) + b(r) \leq {\pi^3 \over 2(r-1)^3}$ for $r >
  1$. Moreover:
  \begin{enumerate}
  \item[(a)] $F(0) = \pi^2$, i.e.\ $g(0) = 0$;
  \item[(b)] $g \geq 0$ on $[0,\infty)$;
  \item[(c)] $\int_0^\infty F(r)\,dr = 8$, i.e.\ $\int_0^\infty
    g(r)\,dr = \pi^2 - 8 = \Xi$.
  \end{enumerate}
\end{lemma}

\begin{proof}
  \emph{Finiteness, continuity, decay.} By Lemma~\ref{l:field}, the
  integrands in \eqref{eq:ab} are dominated, uniformly for $r$ in
  compact subsets of $[0,\infty)$, by an integrable function of $z$:
  \begin{itemize}
  \item for $|z| < 1$, by $C(1 + |\log|z||)^2 + 4\pi^2$, near the edge,
    and by a constant elsewhere;
  \item for $|z| \geq 1$, by $\pi^2 z^{-4}$.
  \end{itemize}
  Since $\nabla U(r,z)$ is continuous in $r$ for every $z\neq0$,
  dominated convergence gives continuity of $a$ and $b$, including at
  $r=1$.  For $r>1$, integrating the bound in Lemma~\ref{l:field}(ii)
  gives $a+b\leq\pi^3/[2(r-1)^3]$.

  \emph{Value at the origin.} On the axis,
  $U(0,z) = 2\pi(\sqrt{1+z^2} - |z|)$ and $U_r(0,z) = 0$. So $a(0) = 0$
  and
  \begin{align}
    b(0) = 8\pi^2\int_0^\infty\Big(1 - {z\over\sqrt{1+z^2}}\Big)^2dz
    =  8\pi^2\Big(2 - {\pi\over2}\Big).
  \end{align}
  Hence $F(0) = 4\pi - 2\pi(2 - {\pi \over 2}) = \pi^2$, which is (a).

  \emph{Derivatives.} We claim that, in the sense of distributions
  on $(0,\infty)$,
  \begin{align}
    \label{eq:Fprime}
    F' = -\frac{1}{2\pi}\left(a' + \frac{a}{r}\right) - 8\delta_1.
  \end{align}
  Indeed, for $r$ in a compact subset of $(0,1)\cup(1,\infty)$,
  $U_r$, $U_z$ and their $r$-derivatives are bounded near $z=0$
  on each side and decay as $O(|z|^{-2})$ and
  $O(|z|^{-3})$, respectively, at infinity. We may therefore
  differentiate under the integral sign in \eqref{eq:ab}.
  Integrating by parts separately on the two half-lines and using
  the traces of $U_z$ at $z=0^\pm$ and \eqref{eq:Ueq} off the plane,
  we obtain
  \begin{align}
    b'(r) &= 2\int_\R U_z U_{zr}\,dz
            = 8\pi\chi_{[0,1)}(r)u'(r)-2\int_\R U_{zz}U_r\,dz\notag \\
    \label{eq:bprime}
    &= 8\pi\chi_{[0,1)}(r)u'(r)+a'(r)+\frac{2a(r)}{r}.
  \end{align}
  Differentiating \eqref{eq:Fg} and using \eqref{eq:bprime} gives
  \eqref{eq:Fprime} away from $r=1$. Since $a$, $b$ and $u$ are
  continuous at $r=1$, the jump of $F$ there is
  $-2u(1)=-8$, proving the claim.

  \emph{Positivity.} For $r\geq 1$, $g = (a+b)/(4\pi) \geq 0$. For
  $0 < r < 1$, \eqref{eq:Fprime} gives
  $g' = {1\over 2\pi}\big(a' + {1\over r}a\big)$. Since $U_r(0,z) = 0$
  and $U_{rr}$ is bounded near the $z$-axis, uniformly in $z$ with
  decay at infinity, we have $a(s) \leq Cs^2$ for small $s$. Hence
  $a(s)/s$ is integrable at $0$. Integrating from $0$ and using
  $g(0) = 0$, $a(0) = 0$,
  \begin{align}
    \label{eq:gformula}
    g(r) = {1\over2\pi}\Big(a(r) + \int_0^r {a(s)\over s}\,ds\Big) \geq
    0, \qquad 0 \leq r < 1 .
  \end{align}
  This proves (b).

  \emph{Integral.} Multiplying \eqref{eq:Fprime} by $r$ and using the
  product rule, we obtain
  \begin{align}
    \left(rF+\frac{ra}{2\pi}\right)'=F-8\delta_1.
  \end{align}
  The expression in parentheses tends to zero as $r\to0$ and is
  $O(r^{-2})$ as $r\to\infty$ by the decay estimate for $a+b$.
  Integrating over $(0,\infty)$ gives $\int_0^\infty F(r)\,dr=8$,
  proving (c).
\end{proof}

\begin{Remark}
  In terms of the inner and outer weights $k(t) := F(1-t)$,
  $t \in [0,1]$, and $e(s) := -F(1+s)$, $s > 0$,
  Lemma~\ref{l:profile}(c) states
  $\int_0^1 (\pi^2 - k(t)) dt + \int_0^\infty e(s) ds = \pi^2 -
  8$. Note that (b) does not require $F(r)$ to be monotone.
\end{Remark}

\section{The outer-boundary estimate}
\label{sec-outer}

\subsection{Fenchel--Legendre duality}

We identify $\mathring{H}^1(\R^3)$ with the space of functions in $L^6(\R^3)$
having square-integrable distributional gradients. For a bounded measurable set
$\Omega \subset \R^2$ let $U_\Omega(x,z) := \int_\Omega (|x-y|^2 +
z^2)^{-1/2}dy$.

\begin{lemma}
  \label{l:duality}
  For every bounded measurable $\Omega\subset\R^2$ and $v \in
  \mathring{H}^1(\R^3)$,
  \begin{align}
    \label{eq:duality}
    V(\Omega) \geq 2\int_\Omega v(x,0)\,dx - {1\over4\pi}\int_{\R^3}
    |\nabla v|^2\,dX,
  \end{align}
  with equality for $v = U_\Omega$. In other words, $V(\Omega)$ is the
  Fenchel--Legendre transform of the quadratic form
  $v\mapsto\frac1{4\pi}\int_{\R^3}|\nabla v|^2$, evaluated at twice
  the charge distribution $\chi_\Omega(x)\,\delta_0(z)$.
\end{lemma}

\begin{proof}
  $U_\Omega \in \mathring{H}^1(\R^3)$ is a weak solution of
  $-\Delta U_\Omega = 4\pi\chi_\Omega(x)\delta_0(z)$. Hence
  $\int\nabla U_\Omega\cdot\nabla v = 4\pi\int_\Omega v(x,0)\,dx$ for
  $v\in\mathring{H}^1(\R^3)$, and in particular
  $\int|\nabla U_\Omega|^2 = 4\pi V(\Omega)$. Expanding $\frac{1}{4\pi}\int|\nabla(v -
  U_\Omega)|^2 \geq 0$ gives \eqref{eq:duality}.
\end{proof}

\subsection{Parallel curves}

Let $\Omega_0\subset\R^2$ be a bounded Jordan domain with $C^2$ boundary of
length $L$. Let $d$ be the signed distance to $\partial \Omega_0$, positive in
$\Omega_0$, and put
\begin{align}
  \label{eq:rho}
  \rho(x) := \big(1 - d(x)\big)_+ .
\end{align}
Then $\rho$ is Lipschitz, $|\nabla\rho| = 1$ a.e.\ on
$\{\rho > 0\}$, $\{\rho < 1\} = \Omega_0$, and $\rho(x) = 1 +
\mathrm{dist}(x,\Omega_0)$ for $x \notin \Omega_0$. Let
$\mathcal L(r) := \mathcal H^1(\{\rho = r\})$.

\begin{lemma}
  \label{l:parallel}
  If $L \geq 2\pi$, then $\mathcal L(r) \leq L + 2\pi(r-1)$ for a.e.\
  $r > 0$.
\end{lemma}

\begin{proof}
  \emph{Inside $(0 < r < 1)$.} Here
  $\{\rho = r\} = \{x\in \Omega_0 : \mathrm{dist}(x,\partial \Omega_0)
  = 1 - r\}$. By the inequality of Fiala and Hartman
  \cite{fiala41,hartman64} (see also \cite[(1.2)]{dkl24}), for a
  bounded simply connected domain with $C^2$ boundary,
  $\mathcal H^1(\{x\in \Omega_0 : \mathrm{dist}(x,\partial \Omega_0) =
  s\}) \leq L - 2\pi s$ for a.e.\ $s>0$ for which this set is
  nonempty. When it is empty the bound $0 \leq L - 2\pi(1-r)$ holds
  because $L\geq 2\pi$.

  \emph{Outside $(r>1)$.} Here $\{\rho = r\} = \{\varphi = r - 1\}$,
  where $\varphi := \mathrm{dist}(\cdot,\overline{\Omega_0})$. Put
  $A(s) := |\{\varphi\leq s\}|$. By Sz.-Nagy's theorem
  \cite[Satz~1]{nagy59}, the function $s\mapsto A(s)-\pi s^2$ is
  concave on $[0,\infty)$. Since $\partial\Omega_0$ is $C^2$, we have
  $A'(0^+)=L$. Thus, by the coarea formula and concavity, we obtain
  the Steiner-type bound (see also \cite[Sec.~7]{treibergs})
  \begin{align}
    \mathcal H^1(\{\varphi=s\}) = A'(s) \leq L + 2\pi s
    \qquad \text{for a.e. } s>0,
  \end{align}
  concluding the proof.
\end{proof}

\subsection{The affine estimate}

\begin{proposition}
  \label{p:affine}
  Let $\Omega\subset\R^2$ be a bounded connected open set with $C^2$
  boundary. Let $\Omega_0$ be the Jordan domain bounded by the outer
  boundary curve of $\Omega$, i.e.\ $\Omega$ with its holes filled,
  and put $L := P(\Omega_0)$ and $h := |\Omega_0\setminus\Omega|$. If
  $L \geq 2\pi$, then
  \begin{align}
    \label{eq:affine}
    V(\Omega) \geq V(B) + \pi^2\big(|\Omega_0| - \pi\big) - \Xi\,(L -
    2\pi) - 4\pi h .
  \end{align}
\end{proposition}

\begin{proof}
  Let $\rho$ be as in \eqref{eq:rho} for $\Omega_0$, and define
  \begin{align}
    v(x,z) := U(\rho(x), z).
  \end{align}
  Thus $v$ is the disk potential with $1-|x|$ replaced by the signed
  distance to $\partial \Omega_0$. On the region where this distance exceeds
  $1$, $v$ is continued by the axis profile $U(0,z)$.

  \emph{Gradient.} The function $v$ is locally Lipschitz away from
  $\partial \Omega_0\times\{0\}$, and
  \begin{align}
    \label{eq:gradv}
    \nabla v = \big(U_r(\rho,z)\nabla\rho,\ U_z(\rho,z)\big) \quad
    \text{a.e.}
  \end{align}
  Since $|\nabla\rho| = 1$ a.e.\ on $\{\rho > 0\}$ and
  $U_r(0,z) = 0$, we get
  \begin{align}
    \label{eq:gradw}
    \int_\R|\nabla v(x,z)|^2\,dz = a(\rho(x)) + b(\rho(x)) \quad
    \text{for a.e.\ } x\in\R^2 .
  \end{align}

  \emph{Admissibility.} By the coarea formula and
  Lemma~\ref{l:parallel},
  \begin{align}
    \label{eq:dirichlet}
    \int_{\R^3}|\nabla v|^2 \, dX = b(0)\,|\{\rho = 0\}| +
    \int_0^\infty (a(r)+b(r))\,\mathcal L(r)\,dr < \infty,
  \end{align}
  since Lemma~\ref{l:profile} gives the continuity of $a$ and $b$ and
  the bound $a(r)+b(r)=O(r^{-3})$ as $r\to\infty$. For each coordinate
  axis, almost every line parallel to it avoids
  $\partial\Omega_0\times\{0\}$. Thus \eqref{eq:gradv} also holds in
  the weak sense. By Lemma~\ref{l:values},
  $0 < v(x,z)\leq u(\rho(x))\leq 2\pi$, while \eqref{eq:U} gives
  $v(X)=O(|X|^{-1})$ at infinity. The boundedness of $v$ and its
  decay at infinity imply that $v\in L^6(\R^3)$. Together with
  \eqref{eq:dirichlet}, this gives $v\in\mathring{H}^1(\R^3)$.

  \emph{Charge on $\Omega_0$.} Recall the definitions of $F$ and $g$
  in \eqref{eq:Fg}. Since $\{\rho < 1\} = \Omega_0$ and
  $v(x,0) = u(\rho(x))$, Fubini's theorem and \eqref{eq:gradw} give
  \begin{align}
    2\int_{\Omega_0} v(x,0)\,dx - {1\over4\pi}\int_{\R^3}|\nabla v|^2
    \, dX =
    \int_{\R^2} F(\rho(x))\,dx = \pi^2|\Omega_0| - \int_{\R^2}g(\rho(x))\,dx .
  \end{align}

  \emph{Charge on $\Omega$.} Since $v(x,0) = u(\rho(x)) \leq 2\pi$ by
  Lemma~\ref{l:values},
  \begin{align}
    2\int_\Omega v(x,0)\,dx \geq 2\int_{\Omega_0} v(x,0)\,dx - 4\pi h .
  \end{align}
  Lemma~\ref{l:duality} therefore gives
  \begin{align}
    \label{eq:step1}
    V(\Omega) \geq \pi^2|\Omega_0| - \int_{\R^2}g(\rho(x))\,dx - 4\pi h .
  \end{align}

  \emph{Coarea.} Since $g \geq 0$ and $g(0) = 0$ by Lemma
  \ref{l:profile}, the set $\{\rho = 0\}$ does not contribute and the
  coarea formula together with Lemma~\ref{l:parallel} give
  \begin{align}
    \int_{\R^2} g(\rho(x))\,dx = \int_0^\infty g(r)\,\mathcal L(r)\,dr
    \leq \int_0^\infty 2\pi r\,g(r)\,dr + (L-2\pi)\int_0^\infty
    g(r)\,dr .
  \end{align}
  The last integral equals $\Xi$ by Lemma~\ref{l:profile}(c).

  \emph{The disk.} For $\Omega = \Omega_0 = B$ we have $\rho(x) = |x|$ and
  $v = U_B$, so \eqref{eq:duality} holds with equality and
  $\int_{\R^2}g(|x|)\,dx = \int_0^\infty 2\pi r\,g(r)\,dr$. The
  computation above with $h = 0$ then gives
  $V(B) = \pi^3 - \int_0^\infty 2\pi r\,g(r)\,dr$. Inserting this into
  \eqref{eq:step1} proves \eqref{eq:affine}.
\end{proof}

\begin{Remark}
  For a bounded simply connected domain $\Omega$ of area $\pi$ with
  $C^2$ boundary, \eqref{eq:affine} reads
  \begin{align}
    V(\Omega) \geq V(B) - \Xi\big(P(\Omega)-2\pi\big).
  \end{align}
  Consequently, for $0<\lambda<1/\Xi\approx 0.534873$, the unit disk
  is, up to translations, the unique global minimizer of $P+\lambda V$
  among all such domains. In particular, the disk remains strictly
  stable under area-preserving boundary perturbations beyond the
  threshold $\lambda_{c1}=m_{c1}/(4\pi^2)=3/(4\sqrt2)\approx 0.530330$
  for unrestricted global minimality (Theorem~\ref{t:B}).
\end{Remark}

The area term $\pi^2(|\Omega_0|-\pi)$ in \eqref{eq:affine} becomes
useful after rescaling. In Sections~\ref{sec:A} and~\ref{sec:B} the
estimate is applied at scales where $|\Omega_0| > \pi$, and this term
does the work.

\section{Properties of minimizers of the whole-plane problem}
\label{sec-wholeplane}

\begin{lemma}[Regularity \cite{km:cpam13}]
  \label{l:reg}
  Every minimizer of \eqref{eq:var} is, up to a null set, a bounded
  connected open set whose boundary is of class $C^{2,\beta}$ for some
  $\beta\in(0,1)$ and which has at most finitely many holes.
\end{lemma}

\begin{lemma}[Non-existence, after \cite{frank16}]
  \label{l:cut}
  If \eqref{eq:var} has a minimizer, then $m \leq 4\pi^2$.
\end{lemma}

\begin{proof}
  Let $\overline{\Omega}$ be a minimizer. For $\nu\in\mathbb S^1$ and
  $t\in\R$, let
  $\overline{\Omega}_{t,\nu}^\pm := \overline{\Omega}\cap
  \{\pm(x\cdot\nu - t) > 0\}$. For a.e.\ $t$ we have
  \begin{align}
    P(\overline{\Omega}_{t,\nu}^+) + P(\overline{\Omega}_{t,\nu}^-)
    = P(\overline{\Omega}) + 2\mathcal H^1(\overline{\Omega}\cap
    \{x\cdot\nu = t\}).
  \end{align}
  Translating $\overline{\Omega}_{t,\nu}^-$ by $-t_0\nu$ and letting
  $t_0\to\infty$ produces competitors of the same area. Minimality of
  $\overline{\Omega}$ then gives
  \begin{align}
    \label{eq:linecut}
    \mathcal H^1(\overline{\Omega}\cap\{x\cdot\nu=t\}) \geq
    {1\over4\pi}\iint_{\overline{\Omega}_{t,\nu}^+
    \times\overline{\Omega}_{t,\nu}^-}  
    {dx\,dy \over |x-y|} .
  \end{align}
  
  Integrating \eqref{eq:linecut} in $t$ over $\R$, we obtain
  $|\overline{\Omega}|=m$ on the left by the coarea formula. On the
  right, a pair $x,y\in\overline{\Omega}$ contributes precisely when
  $y\cdot\nu<t<x\cdot\nu$, an interval of length
  $(\nu\cdot(x-y))_+$. Thus, by Fubini's theorem,
  \begin{align}
    m \geq \frac{1}{4\pi}
    \iint_{\overline{\Omega}\times\overline{\Omega}}
    \frac{(\nu\cdot(x-y))_+}{|x-y|}\,dx\,dy .
  \end{align}
  Averaging over $\nu\in\mathbb S^1$ and using
  $\int_{\mathbb S^1}(\nu\cdot z)_+\,d\nu
  = |z|\int_{-\pi/2}^{\pi/2}\cos\theta\,d\theta = 2|z|$, we get
  \begin{align}
    m \geq \frac{1}{8\pi^2}
    \iint_{\overline{\Omega}\times\overline{\Omega}}
    \frac{\int_{\mathbb S^1}(\nu\cdot(x-y))_+\,d\nu}{|x-y|}
    \,dx\,dy = \frac{m^2}{4\pi^2},
  \end{align}
  which gives the claim.
\end{proof}

\begin{lemma}[Optimal sets for $f^*$]
  \label{l:fopt}
  The infimum in \eqref{eq:fstar} is attained. Let $\Omega^*$ be any
  set attaining it and put $\hat m^* := |\Omega^*|$. Then $\Omega^*$ is a
  minimizer of \eqref{eq:var} with $m=\hat m^*$ and satisfies
  \begin{align}
    P(\Omega^*) = \frac{V(\Omega^*)}{4\pi} = \frac{\hat m^* f^*}{2},
    \qquad Q(\Omega^*) = \min Q.
  \end{align}
\end{lemma}

\begin{proof}
  The attainment of $f^*$ follows by scaling from the result of Frank
  and Lieb \cite[Theorem~3.2 and Remark~3.7]{frank15} for $d=2$ and
  $\lambda=1$ in their notation. We give an alternative proof using
  generalized minimizers.

  \emph{A minimizing sequence.} We first show that in \eqref{eq:fstar}
  we may restrict attention to sets that minimize $E_\infty$ at their
  own mass. For $m>0$, let $e(m)$ denote the infimum in \eqref{eq:var}.
  By \cite[Proposition~1.2]{np21} (see also \cite{kmn:cmp16}), there
  exist finitely many such minimizers $\Omega^*_i$ with total mass
  $m$ and total energy $e(m)$. Thus $e(m)/m$ is a weighted average
  of their energies per unit mass,
  \begin{align}
    \frac{e(m)}{m}
    = \sum_i \frac{|\Omega^*_i|}{m}\,
      \frac{E_\infty(\Omega^*_i)}{|\Omega^*_i|}
    \geq \min_i \frac{E_\infty(\Omega^*_i)}{|\Omega^*_i|}.
  \end{align}
  Since $f^*=\inf_{m>0} e(m)/m$, we can therefore choose minimizers
  $\Omega^*_k$ of \eqref{eq:var} at their respective masses such that
  $E_\infty(\Omega^*_k)/|\Omega^*_k|\to f^*$.

  \emph{Compactness.} We have the following bounds.
  \begin{itemize}
  \item By Lemma~\ref{l:cut}, $|\Omega^*_k| \leq 4\pi^2$.
  \item By the isoperimetric inequality,
    $E_\infty(\Omega^*_k)/|\Omega^*_k| \geq 2\sqrt{\pi/|\Omega^*_k|}$, so $|\Omega^*_k|$ is bounded below.
  \item $P(\Omega^*_k) \leq E_\infty(\Omega^*_k)$ is bounded above.
  \item By Lemma~\ref{l:reg}, $\Omega^*_k$ is connected, so
    $\mathrm{diam}\,\Omega^*_k \leq P(\Omega^*_k)/2$.
  \end{itemize}
  After translation, the $\Omega^*_k$ lie in a fixed disk. By $BV$
  compactness a subsequence converges in $L^1$ to a set $\Omega^*$ with
  $|\Omega^*| = \lim|\Omega^*_k| > 0$. By lower semicontinuity of $P$ and continuity
  of $V$, $E_\infty(\Omega^*)/|\Omega^*| \leq f^*$, so $\Omega^*$ attains $f^*$.

  \emph{Properties.} Let $\Omega^*$ attain $f^*$ and put
  $\hat m^* := |\Omega^*|$. By definition,
  $\hat m^* f^* \leq e(\hat m^*) \leq E_\infty(\Omega^*) = \hat m^* f^*$.
  Thus $\Omega^*$ minimizes \eqref{eq:var} with $m=\hat m^*$.
  Since $f^*=\inf\sqrt{Q/\pi}$, \eqref{eq:dil} with $\mu=1$ gives
  $f^*\geq\sqrt{Q(\Omega^*)/\pi}\geq f^*$. Hence
  $Q(\Omega^*)=\min Q$, and the equality case of \eqref{eq:dil} yields
  $P(\Omega^*)=V(\Omega^*)/(4\pi)=\hat m^* f^*/2$.
\end{proof}

\section{Proof of Theorem~\ref{t:A}}
\label{sec:A}

Let $\Omega^*$ be any minimizer of the energy per unit mass
in \eqref{eq:fstar} and set $\hat m^* := |\Omega^*|$. By
Lemma~\ref{l:fopt}, such a set exists and minimizes $E_\infty$ under
the mass constraint $m=\hat m^*$. Hence $\hat m^*\leq 4\pi^2$ by
Lemma~\ref{l:cut}, while $f^*\leq f_0^*$ by \eqref{eq:mstar0}.

\emph{Choice of scale.} Set
\begin{align}
  \label{eq:scaleA}
  \Omega := \frac{f^*}{4}\,\Omega^*.
\end{align}
By Lemma~\ref{l:fopt}, the ratio of perimeter to area of $\Omega^*$
is $f^*/2$. Since this ratio scales inversely with length, we obtain
\begin{align}
  \label{eq:perarea}
  P(\Omega) = 2A, \qquad A = |\Omega|,
\end{align}
which would also hold a priori if $\Omega$ were a unit disk.

Combining \eqref{eq:perarea} with the isoperimetric inequality gives
$A\geq\pi$. Using \eqref{eq:scaleA} and the bounds on $f^*$ and $\hat m^*$,
we thus obtain
\begin{align}
  \label{eq:area}
  \pi \leq A = \left(\frac{f^*}{4}\right)^2 \hat m^*
  \leq \left(\frac{f_0^*}{4}\right)^2 4\pi^2 = \frac{8\pi}{3}.
\end{align}

The rest of the proof is then to show that $A > \pi$ is impossible
and, hence, by the equality case in the isoperimetric inequality
$\Omega = B$, up to a translation.

\emph{Upper bound from minimality.} By Lemma~\ref{l:fopt},
$Q(\Omega)=Q(\Omega^*)\leq Q(B)=\frac{32}{3}$. Since
$Q(\Omega)=2V(\Omega)/A$ by \eqref{eq:perarea}, we have
$V(\Omega)\leq 16A/3$. Subtracting $V(B)=16\pi/3$ gives
$V(\Omega)-V(B)\leq \frac{16}{3}(A-\pi)$.
To rule out $A>\pi$, it therefore suffices to bound $V(\Omega)-V(B)$
from below by a multiple of $A-\pi$ with coefficient strictly
greater than $16/3$.

The choice of scale \eqref{eq:perarea} gives
$P(\Omega)-2\pi=2(A-\pi)$. Thus, if $\Omega$ has no holes,
Proposition~\ref{p:affine} gives precisely such a lower bound,
with coefficient $\pi^2-2\Xi=8-\Xi>16/3$. We show that the same
bound holds in the presence of holes.

\emph{Holes.} By Lemma~\ref{l:reg}, $\Omega$ is a bounded connected
open set with $C^2$ boundary and finitely many holes. Let $\Omega_0$
be the domain obtained by filling the holes and let $L=P(\Omega_0)$.
Denote by $h$ the total area of the holes and by $\sigma$ the total
length of their boundaries. Then $|\Omega_0|=A+h$ and $L+\sigma=2A$.
In \eqref{eq:affine} the holes therefore contribute
$\Xi\sigma-(4\pi-\pi^2)h$. Since $2\Xi>4\pi-\pi^2$, it suffices
to prove that $\sigma\geq 2h$.

The isoperimetric inequality applied to $\Omega_0$ gives
$L\geq 2\sqrt{\pi(A+h)}$. In particular, we have $L \geq 2\pi$, since
$A\geq\pi$ by \eqref{eq:area}.  In turn, applied to the union of the
holes the isoperimetric inequality gives $\sigma\geq 2\sqrt{\pi
  h}$. Adding the two isoperimetric inequalities then yields
\begin{align}
  \label{eq:isoholes}
  2A = L + \sigma \geq 2\sqrt{\pi(A+h)} + 2\sqrt{\pi h}.
\end{align}
To deduce $\sigma\geq 2h$, it suffices to show that $h\leq\pi$.  By
\eqref{eq:isoholes}, $A-\sqrt{\pi h}\geq\sqrt{\pi(A+h)}$.  Squaring
and canceling $\pi h$ on both sides gives
$A^2-2A\sqrt{\pi h}\geq\pi A$. Dividing by $A$ and using
\eqref{eq:area}, we obtain $2\sqrt{\pi h}\leq A-\pi\leq 5\pi/3$.  Thus
$h\leq 25\pi/36<\pi$, so $\sigma\geq 2\sqrt{\pi h}\geq 2h$.

\emph{Lower bound from the calibration.} Since $L\geq 2\pi$, we may
apply Proposition~\ref{p:affine} to $\Omega$. Substituting
$|\Omega_0|-\pi=(A-\pi)+h$ and $L-2\pi=2(A-\pi)-\sigma$
into \eqref{eq:affine} gives
\begin{align}
  \label{eq:keyA}
  V(\Omega)-V(B)
  \geq (\pi^2-2\Xi)(A-\pi) + \Xi\sigma - (4\pi-\pi^2)h .
\end{align}
By the preceding estimate, the last two terms in \eqref{eq:keyA} have
nonnegative sum. Using $\pi^2-2\Xi=8-\Xi$ and the upper bound from
minimality, we thus obtain
\begin{align}
  (8-\Xi)(A-\pi) \leq V(\Omega)-V(B) \leq \frac{16}{3}(A-\pi).
\end{align}

\emph{Conclusion.} Since $\Xi<8/3$, we have $8-\Xi>16/3$.  The two
bounds are therefore incompatible with $A>\pi$, so we conclude that
$A=\pi$.  Then $P(\Omega) = 2\pi$ with $|\Omega| = \pi$, so $\Omega$
is a disk by the equality case of the isoperimetric inequality. Hence
$f^* = \sqrt{Q(B)/\pi} = f_0^*$, which is \eqref{eq:PV}.  Since
$\Omega^*$ is a disk with $P(\Omega^*) = V(\Omega^*)/(4\pi)$, its
radius is $r_*$ and therefore $\hat m^* = m_*$.

\emph{Equality.} If equality holds in \eqref{eq:PV} for some $\Omega$,
then by \eqref{eq:dil} the set $\mu\Omega$, with
$\mu=\sqrt{4\pi P(\Omega)/V(\Omega)}$, attains $f^*$. The argument
above applies to every set attaining $f^*$, so this dilation, and
hence $\Omega$, is a disk.  \qed

\begin{corollary}
  \label{c:small}
  For $0 < m\leq m_*$, the disk is the unique minimizer of
  \eqref{eq:var}.
\end{corollary}

\begin{proof}
  By \eqref{eq:PV},
  $E_\infty(\Omega) \geq P(\Omega) + {8\over 3\pi P(\Omega)}m^2$. The
  right-hand side is strictly increasing in $P(\Omega)$ on
  $[2\sqrt{\pi m},\infty)$ when $m \leq m_* = 3\pi^2/2$, and it
  equals $E_\infty(B_{r_m})$ at $P = 2\sqrt{\pi m}$.
\end{proof}

\noindent Note that Corollary~\ref{c:small} is superseded by
Theorem~\ref{t:B}, since $m_* < m_{c1}$. 

\section{Proof of Theorem~\ref{t:B}}
\label{sec:B}

Let $\overline{\Omega}$ be a minimizer of \eqref{eq:var} with
$m = \pi r_m^2$. By Lemma~\ref{l:cut},
$\lambda := r_m^2/(4\pi) = m/(4\pi^2) \leq 1$. By Lemma~\ref{l:reg},
$\Omega := r_m^{-1}\overline{\Omega}$ is a bounded connected open set
with $C^2$ boundary and finitely many holes, and $|\Omega| = \pi$. Put
\begin{align}
  \label{eq:sve}
  s := {P(\Omega)\over2\pi} \geq 1, \qquad v := {V(\Omega)\over 2\pi},
  \qquad e := {E_\infty(\overline{\Omega})\over 2\pi r_m} = s + \lambda v .
\end{align}

\emph{Two competitors.} The disk of area $m$ and two disks of area
$m/2$ moved infinitely far apart give
\begin{align}
  \label{eq:e12}
  e \leq \min\{e^{(1)},e^{(2)}\}, \qquad e^{(1)} := 1 + {8\over3}\lambda, \qquad e^{(2)} :=
  \sqrt2 + {8\over 3\sqrt2}\lambda .
\end{align}
Here $e^{(2)}$ is the limit of the normalized energies of the two-disk
configurations, by \eqref{eq:EBR}.
We take the minimum in \eqref{eq:e12} because
$e^{(1)}\leq e^{(2)}$ holds precisely when $m\leq m_{c1}$, and we
have yet to show that the existence of a minimizer implies this bound.

\emph{Step 1: upper bound $s < 2$.} By Theorem~\ref{t:A},
$P(\Omega)V(\Omega) \geq \frac{32}{3}\pi^2$, i.e.\
$sv \geq {8 \over 3}$. Hence
$s + \frac{8\lambda}{3s} \leq e \leq e^{(2)}$, which after multiplication
by $s$ reads
\begin{align}
  \Big(s - \sqrt2\Big)\Big(s - {8\lambda\over 3\sqrt2}\Big) \leq 0 .
\end{align}
Both roots are at most $\max(\sqrt2, 8/(3\sqrt2)) < 2$ for
$\lambda \leq 1$, so $s < 2$.

\emph{Step 2: holes.} Let $\Omega_0$, $L$, $h$ be as in
Proposition~\ref{p:affine} for $\Omega$, let $\sigma := 2\pi s - L$ be
the total length of the hole boundaries, and write $h = \pi q^2$ with
$q\geq 0$. Since $|\Omega_0|=\pi(1+q^2)$, the isoperimetric inequality
gives $L\geq 2\pi\sqrt{1+q^2}\geq 2\pi$. Applied to the union of the
holes, it gives $\sigma\geq 2\sqrt{\pi h}=2\pi q$.  Adding these
bounds and using $L+\sigma=2\pi s$, we obtain
$s\geq\sqrt{1+q^2}+q$. Squaring $s-q\geq\sqrt{1+q^2}$ then gives
$q\leq \frac12(s-s^{-1})<\frac34$, since $s<2$ by Step~1.

To estimate the total area of the holes in terms of their perimeter,
we multiply $2\pi q\leq\sigma$ by $q/2$ and use $q<3/4$. This gives
\begin{align}
  \label{eq:q}
  h=\pi q^2 \leq \frac{q}{2}\,\sigma \leq \frac{3}{8}\,\sigma .
\end{align}

\emph{Step 3: the estimate at scale $t$.} Let $0 < t \leq 1$. The set
$\Omega_t := t^{-1} \Omega$ satisfies the hypotheses of
Proposition~\ref{p:affine}, since its outer perimeter is
$L/t \geq 2\pi$. Its filled set has area $(\pi + h)/t^2$ and its holes
have area $h/t^2$. Since $V(\Omega_t)=t^{-3}V(\Omega)$,
multiplying \eqref{eq:affine} applied to $\Omega_t$ by
$t^2/(2\pi)$ and inserting $L=2\pi s-\sigma$ and $V(B)=16\pi/3$ gives
\begin{align}
  \label{eq:vt}
  \frac vt \geq \frac83 t^2 + \frac{\pi^2}{2}(1-t^2) - \Xi t(s-t)
  + \frac{1}{2\pi}\Big[\Xi t\,\sigma - (4\pi-\pi^2)h\Big].
\end{align}
For $1/\sqrt2\leq t\leq 1$, we have
$\Xi t\geq \Xi/\sqrt2 > \frac38(4\pi-\pi^2)$.
Since $h\leq \frac38\sigma$ by \eqref{eq:q}, the term in square
brackets in \eqref{eq:vt} is therefore nonnegative.

We now separate the term involving $st-1$, which vanishes at $s=1$
when $t=1$ and at $s=\sqrt2$ when $t=1/\sqrt2$. Dropping the
nonnegative term in \eqref{eq:vt} and writing
$t(s-t)=(st-1)+(1-t^2)$, we obtain
\begin{align}
  \frac vt \geq \frac83 t^2
  + \left(\frac{\pi^2}{2}-\Xi\right)(1-t^2) - \Xi(st-1).
\end{align}
Since $\Xi<8/3$, the coefficient of $1-t^2$ is
${\pi^2 \over 2}-\Xi=(8-\Xi)/2>8/3$. Replacing this coefficient by
$8/3$ reduces the sum of the first two terms to
$\frac83 t^2+\frac83(1-t^2)=\frac83$. Hence
\begin{align}
  \label{eq:trial}
  \frac vt \geq \frac83 - \Xi(st-1), \qquad
  \frac{1}{\sqrt2} \leq t \leq 1 .
\end{align}
For $t<1$ the replacement strictly decreases the right-hand side,
since $1-t^2>0$. Thus \eqref{eq:trial} is strict in this case.

\emph{Step 4: the case $1 < s < \sqrt2$.} Taking $t=1$ in
\eqref{eq:trial} gives $v\geq \frac83-\Xi(s-1)$, and so
\begin{align}
  \label{eq:case1}
  e \geq 1 + {8\over3}\lambda + (1 - \Xi\,\lambda)(s-1) =: \phi(s) .
\end{align}
The function $\phi$ is affine, with $\phi(1) = e^{(1)}$ and
\begin{align}
  \phi(\sqrt2) = e^{(2)} + \lambda\big(\sqrt2-1\big)\Big({8\over 3\sqrt2} -
  \Xi\Big) > e^{(2)},
\end{align}
because $\Xi < 8/(3\sqrt2)$. As $\phi(s)$ is a linear interpolation
between $\phi(1)$ and $\phi(\sqrt2)$, for $1 < s < \sqrt2$ we have
$\phi(s) > \min\{e^{(1)},e^{(2)}\}$. Through \eqref{eq:case1}, this
contradicts \eqref{eq:e12}.

\emph{Step 5: the case $\sqrt2 \leq s < 2$.} Taking $t=1/\sqrt2$
in \eqref{eq:trial} gives $v>{8\over 3\sqrt2}-\frac{\Xi}{2}(s-\sqrt2)$.
Hence
\begin{align}
  \label{eq:case2}
  e > e^{(2)} + \Big(1-\frac{\Xi\lambda}{2}\Big)(s-\sqrt2) \geq e^{(2)},
\end{align}
where the last inequality follows from $\Xi<2$ and $\lambda\leq 1$.
This again contradicts \eqref{eq:e12}.

\emph{Conclusion.} Hence $s = 1$, so $P(\Omega) = 2\pi$ with
$|\Omega| = \pi$, and $\overline{\Omega}$ is a disk. This proves that
every minimizer of \eqref{eq:var} is a disk, for every $m$.

A disk is a minimizer only if $e^{(1)} \leq e^{(2)}$. The condition
yields $\lambda \leq 3\sqrt2/8$, or, equivalently,\ $m\leq
m_{c1}$. For $m > m_{c1}$ the disk loses to two sufficiently distant
disks of half the area, so no minimizer exists. For $m\leq m_{c1}$ a
minimizer exists by \cite[Theorem~1]{frank21}.  \qed

\section{Estimates for the periodic problem}
\label{sec:per}

\subsection{Consequences of Theorems~\ref{t:A} and~\ref{t:B}}

By Theorem~\ref{t:A}, every $\Omega\subset\R^2$ of finite perimeter
with $0 < |\Omega| < \infty$ satisfies $E_\infty(\Omega)\geq f^*|\Omega|$ with
$f^* = f_0^*$, with equality if and only if $\Omega$ is a disk of area
$m_*$. By Theorem~\ref{t:B}, $E_\infty(\Omega)\geq e_B(|\Omega|)$ whenever
$|\Omega|\leq m_{c1}$, with $e_B$ as in \eqref{eq:eBdef}. We also need
two elementary facts about $e_B$:
\begin{align}
  \label{eq:eB}
  e_B'(m_*) = {e_B(m_*)\over m_*} = f^*, \qquad e_B''(m) =
  \frac{1}{(\pi m)^{3/2}} \left( m - {\pi^2 \over 2} \right) > 0 \quad
  \text{for } m > {\pi^2\over 2}.
\end{align}
The first holds because $m \mapsto e_B(m)/m$ attains its minimum $f^*$
at $m_*$.

From now on, $N$ is fixed and compatible, and we work in the scaling
regime \eqref{eq:ell}, so that $M=Nm_*$. We denote by $C$ and $c$
positive constants that depend only on $N$ and may change from line
to line. Recall that $\T_L = \ell\T_{L_N}$, and write
$\Phi^L_\Omega(x) := \int_\Omega G_L(x - y)\,dy$.

\subsection{Potential bounds}

For $\Omega\subset\T_L$ with $|\Omega| = M$, Lemma~\ref{l:kernel}(a)
and symmetric decreasing rearrangement \cite[Theorem~3.4]{lieb-loss} give
\begin{align}
  \label{eq:ubound}
  \sup_{\T_L}|\Phi^L_\Omega| \leq \sup_x\int_\Omega
  \frac{dy}{|x-y|_L} + CM\ell^{-1}
  \leq \int_{B_{\sqrt{M/\pi}}} \frac{dy}{|y|} + C
  = 2\sqrt{\pi M} + C =: C_0 .
\end{align}
For the second inequality, we represent $\Omega$ in the period
rectangle centered at $x$, where $|x-y|_L=|x-y|$, and rearrange
$\Omega-x$ into the disk of area $M$ centered at the origin.
Moreover, for $\ell$ large we have
\begin{align}
  \label{eq:Phiholder}
  |\Phi^L_\Omega(x) - \Phi^L_\Omega(x')| \leq C\delta\big(1 +
  |\log \delta|\big), \qquad \delta := |x - x'|_L\leq 1 .
\end{align}
This is a standard log-Lipschitz estimate (see, e.g.,
\cite[Corollary~2.4]{crippa24}). We include a short proof to make
explicit that the constant is independent of $L$ for fixed $N$.
Indeed, Lemma~\ref{l:kernel}(a)--(c) gives $|G_L(z)|\leq C|z|_L^{-1}$
and $|\nabla G_L(z)|\leq C|z|_L^{-2}$ for $z\ne 0$. Since
$B_{2\delta}(x)\subset B_{3\delta}(x')$, the first bound shows that
the contribution of $\Omega\cap B_{2\delta}(x)$ to the difference
in \eqref{eq:Phiholder} is at most $C\delta$. By the mean value
theorem and the second bound, the remaining contribution is at most
\begin{align}
  C\delta\int_{\Omega\setminus B_{2\delta}(x)}\frac{dy}{|x-y|_L^2}
  \leq C\delta\left(\int_{B_2\setminus B_{2\delta}}\frac{dy}{|y|^2}
  + \frac{M}{4}\right)
  = C\delta\left(2\pi|\log\delta| + \frac{M}{4}\right).
\end{align}
This proves \eqref{eq:Phiholder}.

\subsection{Energy upper bound}

\begin{lemma}
  \label{l:upper}
  $\min E_L \leq Ne_B(m_*) + \frac{N m_*^2}{2\pi}\,w_\Lt\,
  \ell^{-1} + C\ell^{-3}$. In particular $\min E_L\leq f^*M +
  C\ell^{-3}$.
\end{lemma}

\begin{proof}
  Let $y_i$ be the points of $(\cR\Lt)\cap\T_{L_N}$ for a compatible $\cR$, and
  let $\Omega_\Lt := \bigcup_i B_{r_*}(\ell y_i)$. The disks are
  disjoint for large $\ell$. By Lemma~\ref{l:expand} in Appendix~\ref{sec-app}, applied to
  disks centered at the points $\ell y_i$, which are at mutual distance
  at least $\ell/C$,
  \begin{align}
    E_L(\Omega_\Lt) = Ne_B(m_*) + {1\over4\pi}\Big(\sum_{i\neq j}
    m_*^2G_L(\ell y_i - \ell y_j) + N m_*^2R_L(0)\Big) +
    O(\ell^{-3}).
  \end{align}
  By \eqref{eq:scaling} and \eqref{eq:w}, the term in parentheses
  equals $2N m_*^2\ell^{-1}w_\Lt$. Finally $Ne_B(m_*) = Nm_*f^* =
  f^*M$, and $w_\Lt < 0$.
\end{proof}

\subsection{Regularity of minimizers}

\begin{lemma}
  \label{l:regunif}
  There exist $\ell_0,\varkappa_0,C>0$ such that for every $\ell\geq\ell_0$,
  every minimizer $\Omega$ of \eqref{eq:min} has the following
  properties.
  \begin{enumerate}
  \item[(i)] Up to a null set, $\Omega$ is an open set whose boundary
    is a finite union
    of disjoint closed curves of class $C^{2,\beta}$ for every
    $\beta<1$, and there is $\mu\in\R$ with $|\mu|\leq C$ such that
    \begin{align}
      \label{eq:ELT}
      \varkappa_\Omega + {1\over2\pi}\Phi^L_\Omega = \mu \quad\text{on
      }\partial\Omega,
    \end{align}
    where $\varkappa_\Omega$ is the curvature of $\partial\Omega$,
    positive for convex sets.
  \item[(ii)] $|\varkappa_\Omega|\leq \varkappa_0$. Along each
    boundary curve, parametrized by arclength, $\varkappa_\Omega$ is
    bounded in $C^{0,\beta}$ by a constant depending only on $N$ and
    $\beta$.
  \item[(iii)] Each boundary curve has length at least $2\pi/\varkappa_0$, and
    $P(\Omega)\leq C$.
  \item[(iv)] Each connected component $\omega$ of $\Omega$ lifts to a
    bounded open set $\tilde\omega\subset\R^2$ with $C^{2,\beta}$
    boundary, $P(\tilde\omega) = P(\omega)$ and
    $\mathrm{diam}\,\tilde\omega\leq P(\omega)/2$.
  \end{enumerate}
\end{lemma}

\begin{proof}
  The result is quite standard. For completeness, below we provide a
  proof, which consists of five steps.
  
  \emph{Step 1: perimeter bound.} By Lemma~\ref{l:kernel}(a),
  $\iint_{\Omega\times\Omega}G_L\geq -CM^2\ell^{-1}$, so
  Lemma~\ref{l:upper} gives $P(\Omega)\leq f^*M + C$.

  \emph{Step 2: quasi-minimality of the perimeter.} Let $F\subset\T_L$
  with $|F| = M$. Since $G_L$ is even,
  \begin{align}
    \iint_{F\times F}G_L - \iint_{\Omega\times\Omega}G_L =
    \int_{\T_L}(\chi_F - \chi_\Omega)(\Phi_F^L + \Phi_\Omega^L).
  \end{align}
  Applying \eqref{eq:ubound} to both $F$ and $\Omega$ and using
  $E_L(\Omega)\leq E_L(F)$, we obtain
  \begin{align}
    P(\Omega)\leq P(F) + A_0|F\,\Delta\,\Omega|, \qquad
    A_0 := \frac{C_0}{2\pi}.
  \end{align}
  In particular, $\Omega$ is a volume-constrained $(A_0,1)$-minimizer of
  the perimeter in the sense of \cite[Definition~6.1]{kmn:cmp16}.

  \emph{Step 3: qualitative regularity and the Euler--Lagrange
    equation.} For each fixed $\ell$, working locally in flat
  coordinates, we apply the regularity theory for volume-constrained
  quasi-minimizers of the perimeter \cite[Section~4]{rigot00} (see
  also \cite[Part~III]{maggi12} and \cite{tamanini82}). Thus the
  boundary of $\Omega$ is a finite union of disjoint closed
  $C^{1,\gamma}$ curves for some $\gamma\in(0,1)$. For a smooth
  vector field $X$, the first variation of the perimeter is given by
  the curvature in the weak sense \cite[Section~17.5]{maggi12}, and
  that of the nonlocal term is
  $\frac1{2\pi}\int_{\partial\Omega}\Phi^L_\Omega\,X\cdot\nu\,d\mathcal H^1$.
  Fix a smooth vector field $Y$ with
  $\int_{\partial\Omega}Y\cdot\nu\,d\mathcal H^1=1$.
  By the implicit function theorem we can correct the flow of $X$
  by that of $Y$ to preserve the total area. Minimality then gives
  $\delta E_L(\Omega)[X]=\mu\int_{\partial\Omega}X\cdot\nu\,d\mathcal H^1$
  with $\mu=\delta E_L(\Omega)[Y]$, which is \eqref{eq:ELT} in the
  weak sense with the same multiplier on every component. Locally,
  $\partial\Omega$ is the graph of a $C^{1,\gamma}$ function $u$, and
  \eqref{eq:ELT} reads
  $\big(u'/(1+u'^2)^{1/2}\big)' = \pm\big(\mu -
  \frac1{2\pi}\Phi^L_\Omega(\cdot,u)\big)$. By \eqref{eq:Phiholder}
  the right-hand side is $C^{0,\beta}$ for every $\beta<1$. Hence
  $u\in C^{2,\beta}$, and \eqref{eq:ELT} holds classically.

  \emph{Step 4: lifting.} We cut the torus along a vertical and a
  horizontal line, both disjoint from $\overline\Omega$. To see that
  this is possible, project $\partial\Omega$ onto the horizontal axis
  modulo $L$. The projection has length at most $P(\Omega)\leq C$.
  For each $x_1$ outside this projection, the vertical line through
  $(x_1,0)$ either misses $\overline\Omega$ or lies entirely in $\Omega$.
  If no vertical cut were possible, all these lines would lie in $\Omega$.
  Each has length $\sqrt3 L$, and the set of such $x_1$ has length at
  least $L-C$. Hence $M=|\Omega|\geq (L-C)\sqrt3 L$, which is impossible
  for large $L$ since $M$ is fixed. The same argument gives a horizontal
  cut.

  Let $Q$ be the open rectangle obtained by cutting the torus along
  these two lines. The projection $p_L$ maps $Q$ bijectively onto the
  torus minus the cuts. Since the cuts miss $\overline\Omega$, each
  component $\omega$, together with its boundary, has a single copy
  in $Q$. Thus $\tilde\omega:=Q\cap p_L^{-1}(\omega)$ is a bounded
  lift of $\omega$. As $p_L$ preserves lengths of curves, we have
  $P(\tilde\omega)=P(\omega)$. The outer boundary of $\tilde\omega$
  has length at least $2\,\mathrm{diam}\,\tilde\omega$, proving (iv).

  \emph{Step 5: the multiplier and the curvature.} Dilate each
  lifted component $\tilde\omega$ about a point $a_\omega\in\tilde\omega$
  by the factor $1+t$ (cf.\ \cite[(4.23)--(4.24)]{kmn:cmp16}).
  The normal speed at $t=0$ is $\varphi(x)=(x-a_\omega)\cdot\nu(x)$
  on $\partial\tilde\omega$. Since the total area and perimeter become
  $(1+t)^2M$ and $(1+t)P(\Omega)$, respectively, the first variation
  formulas give
  \begin{align}
    \int_{\partial\Omega}\varphi\,d\mathcal H^1 = 2M, \qquad
    \int_{\partial\Omega}\varkappa_\Omega\varphi\,d\mathcal H^1
    = P(\Omega).
  \end{align}
  Thus, multiplying the Euler--Lagrange equation \eqref{eq:ELT} by
  $\varphi$ and integrating over $\partial\Omega$, we obtain
  \begin{align}
    P(\Omega) + \frac{1}{2\pi}\int_{\partial\Omega}
    \Phi^L_\Omega\varphi\,d\mathcal H^1 = 2M\mu.
  \end{align}
  By (iv), $|\varphi|\leq\mathrm{diam}\,\tilde\omega\leq P(\Omega)/2$
  on each component. Hence \eqref{eq:ubound} gives
  \begin{align}
    |2M\mu-P(\Omega)| \leq \frac{C_0}{4\pi}P^2(\Omega).
  \end{align}
  Since $M>0$ is fixed, Step~1 yields $|\mu|\leq C$.
  The curvature bounds in (ii) now
  follow from \eqref{eq:ELT}, \eqref{eq:ubound} and \eqref{eq:Phiholder}.
  Finally, each boundary curve has total absolute curvature at least
  $2\pi$ and hence length at least $2\pi/\varkappa_0$, proving (iii).
\end{proof}

For a component $\omega$ we write $E_\infty(\omega) :=
E_\infty(\tilde\omega)$, which is computed in $\R^2$, and
$V(\omega) := V(\tilde\omega)$. Recall the definition of $D_\rho$
in \eqref{eq:deformed-disk}.

\begin{lemma}
  \label{l:circles}
  Let $\alpha\in(0,1)$, and let $\Omega_n\subset\R^2$ be bounded
  connected open sets with barycenters $x_n$ and $C^2$ boundaries
  satisfying (ii) and (iii) of Lemma~\ref{l:regunif} with fixed
  constants, and with
  \begin{align}
    |\Omega_n|\geq \underline m > 0, \qquad
    \mathrm{diam}\,\Omega_n\leq K_0, 
    \qquad E_\infty(\Omega_n) - f^*|\Omega_n|\to0 , 
  \end{align}
  as $n \to \infty$.  Then $|\Omega_n|\to m_*$, and for $n$ large
  $\Omega_n - x_n = r_* D_{\rho_n}$ with
  $\|\rho_n\|_{C^{2,\alpha}}\to0$.
\end{lemma}

\begin{proof}
  Translate each $\Omega_n$ so that $x_n=0$. Since the barycenter
  lies in the convex hull of $\Omega_n$, the diameter bound gives
  $\Omega_n\subset B_{K_0}$. By $BV$ compactness,
  after passing to a subsequence we may assume that $\Omega_n$
  converges in $L^1$ to a set $\Omega$ with $|\Omega| =
  \lim|\Omega_n|\geq \underline m$. By lower semicontinuity of $P$ and continuity
  of $V$ under $L^1$ convergence in a fixed ball, $E_\infty(\Omega)\leq
  f^*|\Omega|$. By Theorem~\ref{t:A}, $\Omega$ is a disk of area $m_*$.
  Since $x$ is bounded on $B_{K_0}$, the $L^1$ convergence gives
  $\int_\Omega x\,dx=\lim_{n\to\infty}\int_{\Omega_n}x\,dx=0$.
  Thus $\Omega=B_{r_*}$. It follows that
  $E_\infty(\Omega_n)\to f^*m_*$ and
  $P(\Omega_n)\to f^*m_* - {1\over 4\pi}V(B_{r_*}) = 2\pi r_*$.

  \emph{No holes.} If $\Omega_n$ had a hole, its outer boundary curve
  would have length at least $2\sqrt{\pi|\Omega_n|}\to2\pi r_*$, and the
  boundary of the hole at least $2\pi/\varkappa_0$. This is impossible for $n$
  large, so $\partial\Omega_n$ is a single Jordan curve.

  \emph{Convergence of the boundary.} We parametrize $\partial\Omega_n$
  counterclockwise by a $1$-periodic curve $\gamma_n:\R\to\R^2$ with
  constant speed $P(\Omega_n)$. Fix $\beta\in(\alpha,1)$. Since
  $|\gamma_n|\leq K_0$ and $\gamma_n''=-P^2(\Omega_n)\varkappa_n\,\nu_n$,
  where $\nu_n$ is the outer normal, (ii) and (iii) give a uniform
  $C^{2,\beta}$ bound on $\gamma_n$. Passing to a subsequence, we obtain
  $\gamma_n\to\gamma$ in $C^{2,\alpha}$ with $|\gamma'|\equiv 2\pi r_*$.

  Since $\Omega_n\to B_{r_*}$ in $L^1$, every ball centered on $\partial B_{r_*}$
  meets both $\Omega_n$ and its complement for all sufficiently large $n$,
  and hence meets $\partial\Omega_n$. By uniform convergence,
  $\partial B_{r_*}\subset\gamma([0,1])$
  (cf.\ \cite[Step~2 of the proof of Proposition~4.4]{mns:cpam27+}).
  Since $\gamma$ has length $2\pi r_*$, it traces $\partial B_{r_*}$ exactly once.

  Thus the maps $u_n:=\gamma_n/|\gamma_n|$ converge in $C^{2,\alpha}$ to
  the diffeomorphism $\gamma/r_*:\R/\Z\to\mathbb S^1$. For large $n$,
  $u_n$ is therefore a diffeomorphism as well, and
  $\rho_n:=r_*^{-1}|\gamma_n\circ u_n^{-1}|-1$ tends to zero in $C^{2,\alpha}$.
  Since the same argument applies to every subsequence, the conclusion
  holds for the entire sequence.
\end{proof}

\section{Proof of Theorem~\ref{t:main}}
\label{sec-mainproof}
\label{sec:main}

Since $\ell=\sqrt{m_*/\bar u}$ by \eqref{eq:ell}, it suffices to
prove the theorem for all sufficiently large $\ell$. Throughout the
proof we assume that $\ell\geq\ell_0$, increasing $\ell_0$ as needed.
Theorem~\ref{t:MS} is used only in Steps~4--6.

Let $\Omega := \Omega_{\bar u}$ be a minimizer. By Lemma~\ref{l:regunif},
$\Omega$ has finitely many connected components $\Omega_1,\dots,\Omega_K$.
Write $m_i := |\Omega_i|$, so that $\sum_i m_i = M$.

\emph{Step 1: the basic inequality.} Lemma~\ref{l:kernel}(a) gives
$G_L(x-y)\geq |x-y|_L^{-1} - C\ell^{-1}$. By Lemma~\ref{l:regunif}(iii)--(iv),
for $\ell$ large each $\Omega_i$ has a lift of diameter less than
$L/2$. Thus for $x,y\in\Omega_i$, the distance $|x-y|_L$ equals
the Euclidean distance between their representatives in the same
lift. Evaluating $E_\infty(\Omega_i)$ on this lift, we obtain
\begin{align}
  \label{eq:basic}
  E_L(\Omega) \geq \sum_i E_\infty(\Omega_i) + {1\over4\pi}\sum_{i\neq
  j}\iint_{\Omega_i\times \Omega_j}{dx\,dy\over|x-y|_L} - CM^2\ell^{-1}.
\end{align}
Combining this with Lemma~\ref{l:upper} and subtracting $f^*M$,
\begin{align}
  \label{eq:budget}
  \sum_i\big(E_\infty(\Omega_i) - f^*m_i\big) + {1\over4\pi}\sum_{i\neq
  j}\iint_{\Omega_i\times \Omega_j}{dx\,dy\over|x-y|_L} \leq
  C\ell^{-1}.
\end{align}
Both sums are nonnegative; for the first this is the definition of
$f^*$.

\emph{Step 2: the components are near-optimal disks.} Let $\underline m := \pi/(\varkappa_0 f^*)$. If $m_i\leq \underline m$, then by
Lemma~\ref{l:regunif}(iii),
\begin{align}
  E_\infty(\Omega_i) - f^*m_i\geq P(\Omega_i) - f^*\underline m\geq{2\pi\over \varkappa_0} -
  {\pi\over \varkappa_0} = {\pi\over \varkappa_0},
\end{align}
which contradicts \eqref{eq:budget} for $\ell$ large. Hence
$m_i > \underline m$ for all $i$. By Lemma~\ref{l:regunif}, the lifts of the
components satisfy the hypotheses of Lemma~\ref{l:circles} with
$K_0 := C/2$, and their deficits tend to zero by \eqref{eq:budget}. By
Lemma~\ref{l:circles}, as $\ell\to\infty$,
\begin{align}
  \max_i\big|m_i - m_*\big|\to0, \qquad \Omega_i = x_i + r_* D_{\rho_i},
  \quad \max_i\|\rho_i\|_{C^{2,\alpha}}\to0,
\end{align}
where $x_i$ is the barycenter of $\Omega_i$. Since $\sum_i m_i = Nm_*$,
we obtain $K = N$ for $\ell$ sufficiently large. Moreover,
$\frac12m_*\leq|\Omega_i|\leq m_{c1}$ for every $i$.

\emph{Step 3: separation.} For $x\in\Omega_i$ and $y\in\Omega_j$, $|x-y|_L\leq|x_i - x_j|_L + 2K_0$.
Hence by \eqref{eq:budget}, for $i\neq j$ and all $\ell$ large enough
we have
\begin{align}
  {(m_*/2)^2 \over |x_i - x_j|_L + 2K_0} \leq \iint_{\Omega_i \times
  \Omega_j}{dx\,dy\over|x-y|_L} \leq C\ell^{-1}.
\end{align}
So $|x_i - x_j|_L\geq c\ell$ for $\ell$ large, which is the separation
claim in (ii), with $c(N) := c$.

\emph{Step 4: reduction to point charges.} Write $m_i = m_* + \delta_i$. Since there are exactly $N$
droplets by Step~2 and their total mass is $M=Nm_*$ by
\eqref{eq:ell}, we have $\sum_i\delta_i=\sum_i m_i-Nm_*=0$.
By Steps~2 and~3, Lemma~\ref{l:expand} applies to
$\Omega_1,\dots,\Omega_N$. It gives
\begin{align}
  \label{eq:split}
  \iint_{\Omega\times\Omega}G_L = \sum_{i}V(\Omega_i) + \cW(\{(m_i,x_i)\}) +
  O(\ell^{-3}),
\end{align}
where
\begin{align}
  \cW(\{(m_i,x_i)\}) := \sum_{i\neq j}m_i m_jG_L(x_i - x_j) + \sum_i m_i^2
  R_L(0).
\end{align}
By Theorem~\ref{t:B}, $E_\infty(\Omega_i)\geq e_B(m_i)$ for each $i$.
Since $m_*=3\pi^2/2$, \eqref{eq:eB} gives $e_B''\geq 2c$ in a
neighborhood of $m_*$ for some $c>0$. By Step~2,
$\max_i|\delta_i|\to0$, so all $m_i$ lie in this neighborhood for
$\ell$ sufficiently large. Taylor's formula at $m_*$ gives
$e_B(m_i)-e_B(m_*)=f^*\delta_i+\tfrac12 e_B''(\xi_i)\delta_i^2$ for
some $\xi_i$ between $m_*$ and $m_i$, where we used
$e_B'(m_*)=f^*$. Upon summing over $i$, the linear terms cancel
because $\sum_i\delta_i=0$. Thus
\begin{align}
  \sum_i\big(e_B(m_i)-e_B(m_*)\big)
  = \frac12\sum_i e_B''(\xi_i)\delta_i^2
  \geq c\sum_i\delta_i^2 .
\end{align}
By Step~3 and Lemma~\ref{l:kernel}, $|G_L(x_i - x_j)|\leq C\ell^{-1}$
for $i\neq j$, and $|R_L(0)|\leq C\ell^{-1}$. Expanding
$m_i = m_* + \delta_i$,
\begin{align}
  \cW(\{(m_i,x_i)\}) \geq \cW(\{(m_*,x_i)\}) - C\ell^{-1}\sum_i|\delta_i| -
  C\ell^{-1}\sum_i\delta_i^2.
\end{align}
Set $y_i:=x_i/\ell\in\T_{L_N}$ for $i=1,\dots,N$.
Recall from \eqref{eq:w} that the Coulombic energy per particle is
$w(\{y_i\})=\frac{1}{2N}\big(\sum_{i\neq j}G_{L_N}(y_i-y_j)
+N R_{L_N}(0)\big)$. By \eqref{eq:scaling}, both the pair interactions
and the regular part at the origin scale as $\ell^{-1}$. Hence
$\cW(\{(m_*,x_i)\})=2N m_*^2\ell^{-1}w(\{y_i\})$.
Combining the preceding estimates with \eqref{eq:split}, taking into
account the factor $\frac1{4\pi}$ in $E_L$ and absorbing
$C\ell^{-1}\sum_i\delta_i^2$ for $\ell$ large gives
\begin{align}
  \label{eq:collect}
  E_L(\Omega) \geq Ne_B(m_*) + \frac{N m_*^2}{2\pi}\,\ell^{-1}w(\{y_i\}) +
  \tfrac{c}{2}\sum_i\delta_i^2 - C\ell^{-1}\sum_i|\delta_i| -
  C\ell^{-3}.
\end{align}
Compare with Lemma~\ref{l:upper}, and use
$C\ell^{-1}|\delta_i|\leq \frac c4\delta_i^2 + C'\ell^{-2}$:
\begin{align}
  \label{eq:final}
  \tfrac c4\sum_i\delta_i^2 + \frac{N m_*^2}{2\pi}\,\ell^{-1}\big(w(\{y_i\}) -
  w_\Lt\big)
  \leq C\ell^{-2}.
\end{align}
By Theorem~\ref{t:MS}, $w(\{y_i\})\geq w_\Lt$, so both terms on the left are
nonnegative. Therefore
\begin{align}
  \label{eq:conclusions}
  \max_i|\delta_i| \leq C\ell^{-1} = C\bar u^{1/2}, \qquad N\big(w(\{y_i\}) -
  w_\Lt\big)\leq C\ell^{-1}.
\end{align}
Together with Step~2 and Lemma~\ref{l:regunif}(i), this proves (i).

\emph{Step 5: convergence to the triangular lattice.} By Step~3, the rescaled centers satisfy $|y_i - y_j|_{L_N}\geq c$
for $i\neq j$. On this compact set of separated configurations $w$ is
continuous. Let $\{y_i^*\}$ be any limit point
of $\{y_i\}$ as $\bar u\to0$. By \eqref{eq:conclusions},
$w(\{y_i^*\}) = w_\Lt$. By Theorem~\ref{t:MS},
$\{y_i^*\} = (a + \cR\Lt)\cap\T_{L_N}$ for some $a$ and
some compatible $\cR$. In (ii) we choose $a$ and $\cR$ to minimize
the Hausdorff distance. This is possible since $\T_{L_N}$ is compact
and there are only finitely many compatible rotations. Since every
limit point is of the above form, this minimum tends to zero.

\emph{Step 6: energy.} The lower bound in \eqref{eq:expansion} follows from
\eqref{eq:collect}, since $w(\{y_i\}) \geq w_\Lt$ and
$\frac c2\sum\delta_i^2 - C\ell^{-1}\sum|\delta_i| \geq -C\ell^{-2}$.
The upper bound is Lemma~\ref{l:upper}. Dividing by
$|\T_L| = Nm_*/\bar u$ and using $\ell^{-1} = (\bar u/m_*)^{1/2}$
gives the expansion per unit area. \qed

\section{Nondegeneracy: proof of Theorem~\ref{t:ND}}
\label{sec:ND}

Fix a compatible $N$ and a compatible rotation $\cR$, and put
$\Lambda:=\cR\Lt$. Recall that $\Lambda_N=L_N\Z\times\sqrt3 L_N\Z$
is the period lattice of $\T_{L_N}$. We identify each displacement
$\zeta\in(\R^2)^N$ with the $\Lambda_N$-periodic function
$\zeta:\Lambda\to\R^2$ defined by $\zeta(p)=\zeta_i$ whenever
$p\equiv y_i^\cR\pmod{\Lambda_N}$.
Consider the perturbed configuration $y_i(t):=y_i^\cR+t\zeta_i$ on
the torus and its periodic extension $\{p+t\zeta(p):p\in\Lambda\}$.

\emph{Step 1: the calibration deficit.}  Clearly, for sufficiently
small $|t|$ the Voronoi cells of the perturbed lattice remain
hexagons, with the perpendicular projection of each generator lying in
the interior of each of its edges. Joining the generator to the
vertices and to these projections divides each cell into twelve right
triangles. Their legs $d_T$ and $h_T$, respectively perpendicular and
parallel to the Voronoi edge, are close to $d_\Lt$ and
$h_\Lt:=d_\Lt/\sqrt3$.

In the notation of \cite{ms:wigner}, let $I(T)$ be the contribution
of such a triangle to the comparison functional and $w_{\xi^*}(T)$
its calibration. By \cite[Lemmas~3.1, 3.4 and 3.6, and
(3.41)]{ms:wigner},
\begin{align}
  Nw(\{y_i(t)\})\geq\sum_T I(T),\qquad
  \sum_T w_{\xi^*}(T)=Nw_\Lt .
\end{align}
Indeed, the comparison potentials agree across edges, and the sums
of cell areas, opening angles and edge counts are $N$, $2\pi N$
and $6N$, respectively. All sums are taken modulo periods.
By \cite[Remark~3.11]{ms:wigner}, for a universal $c_*>0$,
\begin{align}
  I(T)-w_{\xi^*}(T)\geq
  c_*\big((d_T-d_\Lt)^2+(h_T-h_\Lt)^2\big).
\end{align}
Recall that $\mathcal E_\cR$ consists of the edges of $\cR\mathcal T$
modulo the periods of $\T_{L_N}$, counted with multiplicity.
For each $e\in\mathcal E_\cR$ with oriented representative $(p,q)$,
\eqref{eq:edge} gives $\delta_e\zeta=\zeta(q)-\zeta(p)$ and
$n_e=(q-p)/(2d_\Lt)$. Each such edge gives four right triangles, two
on each side of the corresponding Voronoi edge, with common leg
\begin{align}
  d_e(t)=\tfrac12|q-p+t\delta_e\zeta|
        =d_\Lt+\tfrac t2 n_e\cdot\delta_e\zeta+O(t^2).
\end{align}
This count includes both incidences when the adjacent cells are
translates by a period. Thus
\begin{align}
  N\big(w(\{y_i(t)\})-w_\Lt\big)\geq
  4c_*\sum_{e\in\mathcal E_\cR}(d_e(t)-d_\Lt)^2 .
\end{align}
By periodization, $w(\{y_i^\cR\})=w_\Lt$. Thus the smooth function
$t\mapsto w(\{y_i(t)\})$ has a minimum at zero. Dividing by $t^2$ and
passing to the limit gives
\begin{align}
  \label{eq:longitudinal}
  D^2w(\{y_i^\cR\})[\zeta,\zeta]\geq {2c_*\over N}
       \sum_{e\in\mathcal E_\cR}|n_e\cdot\delta_e\zeta|^2 .
\end{align}

\emph{Step 2: a discrete Korn inequality.} Let $v$ be the continuous,
piecewise affine interpolation of $\zeta$ on the reference Delaunay
triangulation $\cR\mathcal T$. In all sums below, $K$ runs over the
equilateral triangles of $\cR\mathcal T$ modulo the periods of
$\T_{L_N}$. On each triangle $K$ let
$A=\nabla v$, $S=(A+A^T)/2$, and let $n_1,n_2,n_3$ be unit vectors
parallel to its three sides. Taking their angles to be $0,\pi/3,2\pi/3$
in suitable coordinates gives
\begin{align}
  \label{eq:idAS}
  \sum_{j=1}^3(n_j\cdot A n_j)^2
  ={3\over8}\left[ (\operatorname{tr}S)^2+2|S|^2\right],\qquad
  \sum_{j=1}^3|A n_j|^2={3\over2}|A|^2 .
\end{align}
Write $A_K$ and $S_K$ for the values of $A$ and $S$ on a triangle
$K$. Expanding the square and integrating by parts twice, using
periodicity, gives the standard identity
\begin{align}
  2 \int_{\T_{L_N}}\left| {\nabla v + (\nabla v)^T \over 2} \right|^2 dx
  =\int_{\T_{L_N}}|\nabla v|^2 \, dx
  +\int_{\T_{L_N}}|\operatorname{div}v|^2 \, dx ,
\end{align}
which extends to $H^1$ by density. Since all triangles have the same
area, it follows that $\sum_K|S_K|^2\geq\tfrac12\sum_K|A_K|^2$.

Since $v$ is affine on $K$, we have
$\delta_e\zeta=v(q)-v(p)=A_K(q-p)=2d_\Lt A_K n_e$ for each edge
$e=(p,q)$ of $K$. Multiplying the two identities in \eqref{eq:idAS}
for the edge directions by $4d_\Lt^2$ and summing over $K$ counts each
edge twice. Hence we have
\begin{align}
  \sum_{e\in\mathcal E_\cR} |n_e\cdot\delta_e\zeta|^2
    &=\tfrac34 d_\Lt^2\sum_K\big((\operatorname{tr}S_K)^2+2|S_K|^2\big),\\
  \sum_{e\in\mathcal E_\cR}|\delta_e\zeta|^2
    &=3d_\Lt^2\sum_K|A_K|^2 .
\end{align}
Dropping the trace term and using the preceding bound on
$\sum_K|S_K|^2$, we obtain
\begin{align}
  \sum_{e\in\mathcal E_\cR} |n_e\cdot\delta_e\zeta|^2
  \geq \tfrac32 d_\Lt^2\sum_K|S_K|^2
  \geq \tfrac34 d_\Lt^2\sum_K|A_K|^2
  = \tfrac14\sum_{e\in\mathcal E_\cR}|\delta_e\zeta|^2 .
\end{align}
Combining this with \eqref{eq:longitudinal} proves \eqref{eq:NDbound}
with $c=c_*/2$. Finally, if the edge sum in \eqref{eq:NDbound}
vanishes, then $\zeta_i=\zeta_j$ at neighboring sites. Since any two
lattice points can be joined by a path of nearest-neighbor edges, all
$\zeta_i$ are equal. Under the constraint $\sum_i\zeta_i=0$, this
implies $\zeta=0$, proving $(\mathrm{ND}_N)$. \qed

\medskip
\noindent\emph{Step 3: Fourier modes and proof of Remark~\ref{r:ND}.}
Choose one vector $a_j$ from each of the three opposite pairs of
nearest neighbors of $0$ in $\Lambda$. For $k\in\Lambda_N^*$ and
$b\in\R^2$, apply \eqref{eq:NDbound} to the real and imaginary parts
of $\zeta(p)=b\,e^{2\pi i k\cdot p}$ and add. The edge sum is
$N|b|^2s(k)$, where
\begin{align}
  s(k):=\sum_{j=1}^3|e^{2\pi i k\cdot a_j}-1|^2
       \geq c_1|k|^2
\end{align}
on the first Brillouin zone. Indeed, the $a_j$ generate $\Lambda$,
so the only zero there is $0$, and the quadratic part at $0$ is
positive definite. For a nontrivial character represented in this
zone, $|k|\geq1/(\sqrt3 L_N)$, so
$s(k)\geq c_1/(3L_N^2)=c_1/(\sqrt3 N)$.
For each class in $\Lambda_N^*/\Lambda^*$ choose a representative $k$
in the first Brillouin zone. For a general displacement $\zeta$, set
$\widehat\zeta(k):=\frac1N\sum_{i=1}^N\zeta_i e^{-2\pi i k\cdot y_i^\cR}$.
If $\sum_i\zeta_i=0$, then $\widehat\zeta(0)=0$. Applying Parseval's
identity to the nearest-neighbor differences and to $\zeta$ gives
the discrete Poincar\'e inequality
\begin{align}
  \label{eq:discretePoincare}
  \sum_{e\in\mathcal E_\cR}|\delta_e\zeta|^2
  = N\sum_{k\ne0}s(k)|\widehat\zeta(k)|^2
  \geq \frac{c_1}{\sqrt3}\sum_{k\ne0}|\widehat\zeta(k)|^2
  = \frac{c_1}{\sqrt3 N}\sum_{i=1}^N|\zeta_i|^2 .
\end{align}

To evaluate the left-hand side of \eqref{eq:NDbound} on a Fourier
mode, observe that for $x\notin\Lambda_N$,
\begin{align}
  D^2G_{L_N}(x)=\sum_{p_N\in\Lambda_N}D^2W(x+p_N).
\end{align}
Indeed, differentiate \eqref{eq:periodize} for
$m\Lambda_N\subset\Lambda_N$ and choose the representatives
$p_N$ in the centered period rectangle of $m\Lambda_N$.
By scaling and smoothness of the regular part, replacing
$D^2G_{mL_N}(x+p_N)$ by $D^2W(x+p_N)$ costs $O(m^{-3})$
per term for fixed $x,N$. The total error tends to zero, and the
series converges absolutely since $D^2W(p)=O(|p|^{-3})$.

We differentiate \eqref{eq:w} twice and add the values of the Hessian
on the real and imaginary parts of the Fourier mode above. Using
$|e^{i\alpha}-e^{i\beta}|^2=2\big(1-\cos(\alpha-\beta)\big)$
and the preceding formula for $D^2G_{L_N}$, we obtain
\begin{align}
  {1\over 2N}\sum_{i\ne j}
    |e^{2\pi i k\cdot y_i^\cR}-e^{2\pi i k\cdot y_j^\cR}|^2\,
    b\cdot D^2G_{L_N}(y_i^\cR-y_j^\cR)b
  = b\cdot\mathfrak D(k)b .
\end{align}
For each fixed $i$, the differences $y_i^\cR-y_j^\cR+p_N$ with
$j\ne i$ and $p_N\in\Lambda_N$ run through
$\Lambda\setminus\Lambda_N$ exactly once. The omitted nonzero periods
contribute zero in \eqref{eq:dyn}. Thus $\mathfrak D(k)\geq c s(k)I$.
The same estimate holds on $(m\Lambda_N)^*=m^{-1}\Lambda_N^*$ for
every positive integer $m$, since $m^2N$ is compatible with the same
rotation and $c$ is universal. These wave vectors are dense in $\R^2$,
and \eqref{eq:dyn} converges uniformly by absolute
summability. Continuity gives the estimate throughout the first
Brillouin zone. \qed

\section{Exact crystallization: proof of Theorem~\ref{t:exact}}
\label{sec:exact}

Throughout this section $N$ is compatible and $\alpha\in(0,1)$ is
fixed. We use Theorem~\ref{t:ND} only through $(\mathrm{ND}_N)$.
We set $\eps:=\ell^{-1}=(\bar u/m_*)^{1/2}$ and allow the positive
constants $c,C$ to depend on $N$ and $\alpha$.

\subsection{Strict stability of the disk}

The following inequality is contained in the proof of
Theorem~\ref{t:B}.

\begin{lemma}
  \label{l:stab}
  Let $0 < m < 4\pi^2/\Xi$, and let $\Omega\subset\R^2$ be a bounded
  connected open set with $C^2$ boundary, $|\Omega| = m$ and
  $P(\Omega) < 4\sqrt{\pi m}$. Then
  \begin{align}
    \label{eq:stab}
    E_\infty(\Omega) - e_B(m) \geq \Big(1 - {\Xi m\over4\pi^2}\Big)\Big(P(\Omega) -
    2\sqrt{\pi m}\Big).
  \end{align}
\end{lemma}

Note that $4\pi^2/\Xi \approx 21.12 > m_{c1}$.

\begin{proof}
  Put $r_m:=\sqrt{m/\pi}$, $\lambda := m/(4\pi^2)$ and
  $\widetilde\Omega := r_m^{-1}\Omega$, and define $s$ and $v$ for
  $\widetilde\Omega$ as in Section~\ref{sec:B}. Steps~2 and~3 there
  use neither the minimality of $\Omega$ nor $m\leq m_{c1}$, but only
  that $\widetilde\Omega$ is a bounded connected open set with $C^2$
  boundary, $|\widetilde\Omega| = \pi$ and $s < 2$. In particular,
  filling the holes of $\widetilde\Omega$ gives a set
  $\widetilde\Omega_0$ of area at least $\pi$, so the isoperimetric
  inequality gives
  $L:=P(\widetilde\Omega_0)\geq 2\sqrt{\pi|\widetilde\Omega_0|}\geq
  2\pi$ as required in Proposition~\ref{p:affine}. Thus
  \eqref{eq:trial} with $t=1$ gives $v\geq\frac83 - \Xi(s-1)$, and
  \begin{align}
    {E_\infty(\Omega)\over 2\pi r_m} = s + \lambda v \geq 1 +
    {8\over3}\lambda + 
    (1 - \Xi\lambda)(s - 1).
  \end{align}
  The proof is then concluded by multiplying by $2\pi r_m$, and using
  $2\pi r_m(1 + \frac83\lambda) = e_B(m)$ by \eqref{eq:EBR}, and
  $2\pi r_m(s-1) = P(\Omega) - 2\sqrt{\pi m}$.
\end{proof}

We now choose coordinates in which the area is affine. For a related
analysis of disk perturbations with a screened two-dimensional
interaction, see \cite{m:cmp10}. Write
$\xi(\theta)=(\cos\theta,\sin\theta)$ and identify functions on
$\mathbb S^1$ with $2\pi$-periodic functions of $\theta$. We use
$C^{n,\alpha}$ for the usual H\"older spaces on $\mathbb S^1$.
For $u$ small in $C^{2,\alpha}$ put
\begin{align}
  \label{eq:area-coordinate}
  \rho=\sqrt{1+2u}-1,\qquad
  \mathcal D(u):=r_* D_\rho,\qquad
  |\mathcal D(u)|=m_*+r_*^2\int_0^{2\pi}u\,d\theta.
\end{align}
Here $D_\rho$ is defined in \eqref{eq:deformed-disk}.

In this section we center each droplet at its \emph{geometric median}
(see \cite{small90,arnaudon13}).  For a bounded planar set $\omega$ of
positive area this is the unique minimizer $a$ of
$z\mapsto\int_\omega |x-z|\,dx$. Indeed, this function is coercive and
strictly convex since $\omega$ is not contained in a
line. Differentiating gives $\int_\omega (x-a)/|x-a|\,dx=0$. For
$\omega=\mathcal D(u)$, integration in polar coordinates $x=r\xi$
gives
\begin{align}
  \int_{\mathcal D(u)}\frac{x}{|x|}\,dx
    =\int_0^{2\pi}\!\int_0^{r_*\sqrt{1+2u}}\xi\,r\,dr\,d\theta
    =\frac{r_*^2}{2}\int_0^{2\pi}(1+2u)\xi\,d\theta
    =r_*^2\int_0^{2\pi} u\xi\,d\theta.
\end{align}
Thus the geometric median is zero precisely when
\begin{align}
  u\in C^{2,\alpha}_\perp
  :=\Big\{h\in C^{2,\alpha}:\int_0^{2\pi} h\xi\,d\theta=0\Big\}.
\end{align}
This removes the first Fourier modes while keeping the area affine.

\begin{lemma}[Convexity near the disk]
  \label{l:shapeconvex}
  Put $\mathscr E_\infty(u):=E_\infty(\mathcal D(u))$. For some $c,\delta>0$,
  \begin{align}
    \label{eq:shapeconvex}
    D^2\mathscr E_\infty(u)[h,h]\geq c\|h\|_{H^1}^2
    \qquad\text{if }\|u\|_{C^{2,\alpha}}<\delta,\quad
    u,h\in C^{2,\alpha}_\perp.
  \end{align}
\end{lemma}

\begin{proof}
  \emph{Step 1: the second variation at the disk.}
  We first prove the estimate at $u=0$, deferring the justification
  of the differentiations to Step~2. Let $\bar h=(2\pi)^{-1}\int_0^{2\pi} h\,d\theta$ and
  $m(t)=|\mathcal D(th)|=m_*+2m_*\bar h t$. The perimeter is
  \begin{align}
    \label{eq:area-perim}
    P(\mathcal D(u))=r_*\int_0^{2\pi}\sqrt{1+2u+\frac{u_\theta^2}{1+2u}}\,d\theta .
  \end{align}
  Subtracting $2\sqrt{\pi m(t)}=2\pi r_*\sqrt{1+2\bar h t}$
  from the expansion at $u=th$ gives
  \begin{align}
    \label{eq:perim-deficit}
    P(\mathcal D(th))-2\sqrt{\pi m(t)}
    =\frac{r_*t^2}{2}\int_0^{2\pi}\big(h_\theta^2-(h-\bar h)^2\big)\,d\theta+o(t^2).
  \end{align}
  Apply Lemma~\ref{l:stab} at mass $m(t)$, which is admissible for
  small $|t|$. At $t=0$, equality holds in \eqref{eq:stab}.  Moreover,
  by \eqref{eq:perim-deficit}, the perimeter deficit and its first
  derivative vanish there. Comparing second derivatives then gives
  \begin{align}
    \label{eq:diskcoercive}
    D^2\mathscr E_\infty(0)[h,h]
    \geq 4m_*^2 e_B''(m_*)\bar h^2
    +r_*\Big(1-\frac{\Xi m_*}{4\pi^2}\Big)
    \int_0^{2\pi}\big(h_\theta^2-(h-\bar h)^2\big)\,d\theta .
  \end{align}
  By \eqref{eq:eB}, $e_B''(m_*)>0$. Moreover,
  $1-\frac{\Xi m_*}{4\pi^2}>0$ since $m_*<4\pi^2/\Xi$.
  Since $h-\bar h$ has no Fourier modes $0,\pm1$, the Poincar\'e
  inequality gives $\int_0^{2\pi}(h-\bar h)^2\,d\theta
  \leq\frac14\int_0^{2\pi}h_\theta^2\,d\theta$.
  Thus the right-hand side controls $\|h\|_{H^1}^2$.
  The same comparison of first derivatives, now for arbitrary $h$,
  gives $D\mathscr E_\infty(0)[h]=2m_*e_B'(m_*)\bar h$.

  \emph{Step 2: continuity of the second variation.}
  We claim that for $\|u\|_{C^1}$ small,
  \begin{align}
    \label{eq:shape-cont}
    |(D^2\mathscr E_\infty(u)-D^2\mathscr E_\infty(0))[h,h]|
    \leq C\|u\|_{C^1}\|h\|_{H^1}^2.
  \end{align}
  For the perimeter this follows from \eqref{eq:area-perim} by
  smoothness of the integrand in $(u,u_\theta)$. For the Coulombic
  term we change variables to the fixed disk
  (cf.~\cite[(7.17)--(7.24)]{km:cpam13}). We extend angular functions
  to $\R^2\setminus\{0\}$ by keeping them constant along each ray
  from the origin. The radial map
  $T_u(x)=\sqrt{1+2u(x)}\,x$, with $T_u(0)=0$, takes $B_{r_*}$ onto
  $\mathcal D(u)$ with Jacobian $1+2u(x)$ a.e. Thus
  \begin{align}
    \label{eq:fixed-disk}
    V(\mathcal D(u))=\iint_{B_{r_*}\times B_{r_*}}
    \frac{(1+2u(x))(1+2u(y))}{|T_u(x)-T_u(y)|}\,dx\,dy.
  \end{align}
  Since the integrand is symmetric in $x$ and $y$, we may assume
  $r\geq s$ and write $x=r\xi(\theta)$,
  $y=s\xi(\theta+\varphi)$, with $0<|\varphi|\leq\pi$. Write
  $a_z=\sqrt{1+2u(z)}$ and
  $\delta_\varphi
  u(\theta)=(u(\theta+\varphi)-u(\theta))/\varphi$. Then
  \begin{align}
    \label{eq:radial-difference}
    \frac{T_u(x)-T_u(y)}{|x-y|}
    =a_x\frac{x-y}{|x-y|}
    -\frac{2 \varphi \delta_\varphi u(\theta)}{(a_x+a_y) |x-y|} \, y.
  \end{align}
  Since $|x-y|\geq 2s|\sin(\varphi/2)|\geq 2s|\varphi|/\pi$, for small
  $\|u\|_{C^1}$ the left-hand side therefore has length at least
  $1/2$. Consequently the integrand in \eqref{eq:fixed-disk} is
  $|x-y|^{-1}$ times a smooth function of the three variables
  $u(\theta)$, $u(\theta+\varphi)$ and $\delta_\varphi u(\theta)$,
  with uniformly bounded derivatives near zero.  This justifies
  differentiation under the integral sign.

  By the mean value theorem, the change from $0$ to $u$ in the
  second derivative of the integrand in direction $h$ is bounded by
  \begin{align}
    \frac{C\|u\|_{C^1}}{|x-y|}
    \big(h^2(\theta)+h^2(\theta+\varphi)+|\delta_\varphi h(\theta)|^2\big).
  \end{align}
  For fixed $r,s,\varphi$, the denominator is independent of $\theta$.
  By the standard difference quotient estimate,
  $\int_0^{2\pi} |\delta_\varphi h|^2\,d\theta\leq\int_0^{2\pi}
  h_\theta^2\,d\theta$. Integrating first in $\theta$ and using the
  integrability of $|x-y|^{-1}$ on $B_{r_*}\times B_{r_*}$ proves
  \eqref{eq:shape-cont}. Step~1 then gives \eqref{eq:shapeconvex} for
  small~$\delta$.
\end{proof}

\subsection{Joint local convexity}

Fix a compatible rotation $\cR$ and an enumeration $\{y_i^\cR\}$ of
the lattice sites in $\T_{L_N}$. We now use $y_i$ for the geometric
median of a bounded lift of $\Omega_i$, divided by $\ell$ and taken
modulo the periods of $\T_{L_N}$. Up to a common translation, nearby
labeled centers have the form $y_i=y_i^\cR+\zeta_i$, with
$\sum_i\zeta_i=0$. Indeed, take the small displacements from the
reference sites and subtract their mean. This fixes the translation
uniquely for small displacements. Write $\mathcal D_i=\mathcal D(u_i)$
with $u_i\in C^{2,\alpha}_\perp$. By \eqref{eq:area-coordinate}, the
constraint $\sum_i|\mathcal D_i|=M$ amounts to
$\sum_i\int_0^{2\pi} u_i\,d\theta=0$.  Thus our coordinates
$(\zeta,u)$ belong to $Z\times X$, where
\begin{align}
  Z&:=\Big\{\zeta\in(\R^2)^N:\sum_i\zeta_i=0\Big\},\\
  X&:=\Big\{u\in(C^{2,\alpha}_\perp)^N:\sum_i\int_0^{2\pi} u_i\,d\theta=0\Big\}.
\end{align}
For small $\delta>0$ let
\begin{align}
  \mathcal B:=\Big\{(\zeta,u)\in Z\times X:|\zeta|<\delta,\quad
      \max_i\|u_i\|_{C^{2,\alpha}}<\delta\Big\}.
\end{align}
Since the reference sites are separated, for small $\eps>0$ the
droplets in $\Omega:=\bigcup_i(\ell y_i+\mathcal D_i)$ are disjoint and
$|\Omega|=M$. By \eqref{eq:RT} and \eqref{eq:scaling},
\begin{align}
  \label{eq:Eresc}
  \mathscr E_\eps(\zeta,u):=E_L(\Omega)
  =\sum_i\mathscr E_\infty(u_i)+\frac{\eps}{4\pi}\mathcal J_\eps(\zeta,u),
\end{align}
where
\begin{align}
  \mathcal J_\eps(\zeta,u)
  &:=\sum_{i\ne j}\iint_{\mathcal D_i\times \mathcal D_j}
    G_{L_N}\big(y_i-y_j+\eps(x-x')\big)\,dx\,dx' \notag \\
  &\quad+\sum_i\iint_{\mathcal D_i\times \mathcal
    D_i}R_{L_N}\big(\eps(x-x')\big)\,dx\,dx'. 
\end{align}
The kernels here are smooth with uniformly bounded derivatives,
also at $\eps=0$. In particular, by \eqref{eq:w},
\begin{align}
  \label{eq:J0}
  \mathcal J_0(\zeta,0)=2Nm_*^2w(\{y_i^\cR+\zeta_i\}).
\end{align}

\begin{lemma}[Joint local convexity]
  \label{l:jointconvex}
  There exist $\delta,c>0$ such that for all sufficiently
  small $\eps>0$, all $(\zeta,u)\in\mathcal B$ and all
  $(z,h)\in Z\times X$,
  \begin{align}
    \label{eq:jointconvex}
    D^2\mathscr E_\eps(\zeta,u)[(z,h),(z,h)]
    \geq c\left(\eps|z|^2+\sum_i\|h_i\|_{H^1}^2\right).
  \end{align}
  Consequently there is at most one critical point in $\mathcal B$.
  If $(\zeta^*,u^*)$ is such a point, then throughout $\mathcal B$,
  \begin{align}
    \label{eq:jointcost}
    \mathscr E_\eps(\zeta,u)-\mathscr E_\eps(\zeta^*,u^*)
    \geq\frac c2\left(\eps|\zeta-\zeta^*|^2+
        \sum_i\|u_i-u_i^*\|_{H^1}^2\right).
  \end{align}
\end{lemma}

\begin{proof}
  By \eqref{eq:J0} and $(\mathrm{ND}_N)$, the Hessian of
  $\mathcal J_0$ in the $\zeta$ variables at $(0,0)$ is positive
  definite on $Z$. By continuity, for some $a>0$ and small
  $\delta,\eps$,
  \begin{align}
    \frac1{4\pi}D^2_{\zeta\zeta}\mathcal J_\eps(\zeta,u)[z,z]
    \geq a|z|^2.
  \end{align}
  To estimate the remaining derivatives, use polar coordinates
  $x=r_*\sqrt{2\tau}\,\xi(\theta)$ in $\mathcal D_i$, so that
  $dx=r_*^2\,d\tau\,d\theta$ and $0\leq\tau\leq{1\over 2}+u_i(\theta)$.  The
  upper limits are affine in $u_i$ and stay away from zero.
  Differentiating once or twice therefore gives bounded factors times
  $h_i$, $h_i h_j$ or $h_i^2$. By Cauchy--Schwarz inequality, with
  $\|h\|_{L^2}^2=\sum_i\|h_i\|_{L^2}^2$,
  \begin{align}
    |D^2_{\zeta u}\mathcal J_\eps[z,h]|&\leq C|z|\|h\|_{L^2},\\
    |D^2_{uu}\mathcal J_\eps[h,h]|&\leq C\|h\|_{L^2}^2.
  \end{align}
  By Young's inequality the mixed term in the Hessian of
  \eqref{eq:Eresc} is bounded in absolute value by
  $\tfrac12 a\eps |z|^2+C\eps\|h\|_{L^2}^2$.
  For small $\eps$, Lemma~\ref{l:shapeconvex} absorbs the latter
  term and the contribution of $D^2_{uu}\mathcal J_\eps$.
  This proves \eqref{eq:jointconvex}. Integrating along segments in
  the convex set $\mathcal B$ gives strict convexity and
  \eqref{eq:jointcost}.
\end{proof}

\noindent For a related argument based on the coercivity of the second
variation modulo translations, see \cite[Section~3]{acerbi13}.

\subsection{Proof of Theorem~\ref{t:exact}}

\emph{Step 1: periodicity.} We first pass from the barycenters in
Theorem~\ref{t:main} to geometric medians. Fix a droplet and let
$\omega$ denote a lift translated so that its barycenter is at the
origin. By Theorem~\ref{t:main}(i), as $\bar u\to0$ the function
$z\mapsto\int_\omega |x-z|\,dx$ converges locally uniformly to the
corresponding function for $B_{r_*}$. Its minimizer stays bounded
since it lies in the convex hull of $\omega$, and hence tends to zero
by uniqueness for the disk. Thus, after rescaling by $\ell^{-1}$, the
geometric medians and the barycenters of the droplets differ by
$o(\ell^{-1})$. After subtracting the median, the boundary
parametrization still converges to $r_*\xi$ in $C^{2,\alpha}$. The map
from the polar angle about the barycenter to the polar angle about the
geometric median is therefore a diffeomorphism converging to the
identity in $C^{2,\alpha}$. Composing the radial distance with its
inverse gives the same convergence of radial graphs as in
Theorem~\ref{t:main}(i) (cf.~\cite[Lemma~3.8]{acerbi13} and
\cite[Lemma~1.5]{degennaro24}).

Thus, for small $\bar u$, each minimizer is represented, after
translation and relabeling, by some $(\zeta,u)\in\mathcal B$ for a
compatible $\cR$. Indeed, Theorem~\ref{t:main}(ii) and separation give
a unique matching with the sites of a fixed nearby lattice translate,
and $u_i\to0$ in $C^{2,\alpha}$ by \eqref{eq:area-coordinate}. The
neighborhoods can be chosen uniformly since there are only finitely
many compatible rotations modulo $\pi/3$. Every point of $\mathcal B$
gives an admissible competitor, so $(\zeta,u)$ minimizes
$\mathscr E_\eps$ there and is its unique critical point by
Lemma~\ref{l:jointconvex}.

Translations by vectors in $\ell\cR\Lt$ preserve the energy and
permute the pairs $(\zeta_i,u_i)$ among the lattice sites, leaving
$\mathcal B$ invariant. Since these translations act transitively
on the sites, uniqueness implies that all $u_i$ coincide and all
$\zeta_i$ are equal, hence zero since $\sum_i\zeta_i=0$.

The droplets are therefore translates of a single set $D_\cR$ of
area $m_*$ with geometric median zero. By uniqueness in $\mathcal B$,
$D_\cR$ depends only on the orientation $\cR$. Thus every minimizer
with this orientation is a translate of $\Omega^*_\cR$, proving (ii).
Since minimizers exist, at least one compatible orientation occurs.

\emph{Step 2: orientations and symmetry.} By Lemma~\ref{l:cell},
the energy of the periodic configuration with droplet $D_\cR$ is
$N\cE_{\Lambda_\cR}(D_\cR)$. If $Q$ is orthogonal and
$Q\Lambda_\cR=\Lambda_{\cR'}$ for some compatible $\cR'$, then
$G_{\Lambda_{\cR'}}(Qx)=G_{\Lambda_\cR}(x)$ by \eqref{eq:GT}.
Thus repeating $QD_\cR$ on $\Lambda_{\cR'}$ gives a minimizer
of the same energy. It lies in the neighborhood for $\cR'$ with
zero displacements. By uniqueness there, $QD_\cR=D_{\cR'}$.
Taking $Q=\cR'\cR^{-1}$ gives all compatible orientations, and
taking $Q\in\mathcal G_\cR$ gives the asserted symmetry. In
particular, $D_\cR=-D_\cR$, so its barycenter is zero.

\emph{Step 3: the size of the deformation.}  Write
$D=D_\cR=\mathcal D(u)=r_*D_\rho$, where $u$ now denotes the common
area coordinate of the droplets. Since $\int_0^{2\pi} u\,d\theta=0$
and $\int_0^{2\pi} u\xi\,d\theta=0$, the segment $\mathcal D(tu)$,
$0\leq t\leq1$, preserves both the area and the geometric median. By
\eqref{eq:cell} and \eqref{eq:scaling}, the energy per droplet on this
segment is
\begin{align}
  \label{eq:segment}
  f(t):=\cE_{\Lambda_\cR}(\mathcal D(tu))
  =\mathscr E_\infty(tu)+\frac{\eps}{4\pi}\iint_{\mathcal
  D(tu)\times \mathcal D(tu)} 
  R\big(\eps(x-y)\big)\,dx\,dy,
\end{align}
where $R:=R_{\cR\Lt}$. We have
$Nf(t)=\mathscr E_\eps\big((0,\dots,0),(tu,\dots,tu)\big)$.  Thus
$f'(1)=0$ by stationarity at the minimizer and
$f''(t)\geq c\|u\|_{H^1}^2$ by \eqref{eq:jointconvex}. In particular,
\begin{align}
  \label{eq:forcing}
  c\|u\|_{H^1}^2\leq f'(1)-f'(0)=|f'(0)|.
\end{align}

The smooth function $R$ is invariant under rotation by $\pi/3$.
A homogeneous polynomial of degree $j$ has angular modes $|k|\leq j$,
and this symmetry allows only $k\in6\Z$. Thus the Taylor polynomial
through degree five is radial, and we may write
\begin{align}
  R(x)=c_0+c_2|x|^2+c_4|x|^4+\widetilde R(x),\qquad
  \|\widetilde R(\eps\,\cdot)\|_{C^1(B_{4r_*})}\leq C\eps^6.
\end{align}
Put
$\gamma_\rho(\theta)=r_*(1+\rho(\theta))\xi(\theta)$ and
\begin{align}
  \Psi(\rho)(\theta):=\int_{r_*D_\rho}
    R\big(\eps(\gamma_\rho(\theta)-y)\big)\,dy .
\end{align}
Let $\psi_\eps$ be the value of $\Psi(0)(\theta)$ obtained by replacing
$R$ by its radial Taylor polynomial. By rotational symmetry of the
disk, $\psi_\eps$ is independent of $\theta$, and the remainder estimate
gives $\|\Psi(0)-\psi_\eps\|_{C^{0,\alpha}}\leq C\eps^6$.
Since $\int_0^{2\pi}u\,d\theta=0$, the first variations of both the
isolated energy and the polynomial part of the interaction vanish
at the disk. Differentiating \eqref{eq:segment} in polar coordinates
therefore gives
\begin{align}
  |f'(0)|\leq C\eps\|\Psi(0)-\psi_\eps\|_{L^\infty}\|u\|_{L^1}
  \leq C\eps^7\|u\|_{H^1}.
\end{align}
By \eqref{eq:forcing} and \eqref{eq:area-coordinate},
$\|\rho\|_{H^1}\leq C\|u\|_{H^1}\leq C\eps^7$.

\emph{Step 4: the curvature estimate.}
By \eqref{eq:ELT} and \eqref{eq:periodize}, on $\partial D$ we have
\begin{align}
  \label{eq:cellEL}
  \varkappa_D+\frac1{2\pi}\big(\mathcal U(\rho)+\eps\Psi(\rho)\big)
  =\mu,\qquad
  \mathcal U(\rho)(\theta):=\int_{r_*D_\rho}
     \frac{dy}{|\gamma_\rho(\theta)-y|}.
\end{align}
Here $\varkappa_D = \varkappa_D(\theta)$ is the curvature of
$\partial D$ evaluated at $\gamma_\rho(\theta)$.  We claim that
\begin{align}
  \label{eq:boundary-est}
  \|\mathcal U(\rho)-\mathcal U(0)\|_{C^{0,\alpha}}
    +\|\Psi(\rho)-\Psi(0)\|_{C^{0,\alpha}}
  \leq C\|\rho\|_{C^{1,\alpha}}.
\end{align}
Indeed, for $x=r_*\xi(0)$ the change of variables as in
\eqref{eq:fixed-disk} gives
\begin{align}
  \label{eq:boundary-potential}
  \mathcal U(\rho)(0)=\int_{B_{r_*}}
    \frac{1+2u(y)}{|T_u(x)-T_u(y)|}\,dy .
\end{align}
For two small perturbations $u,\tilde u$, the denominators in
\eqref{eq:boundary-potential} are bounded below by $\frac12|x-y|$.
Again writing $y=s\xi(\varphi)$ with $0 < |\varphi|\leq\pi$, we have
$s|\varphi|\leq\frac{\pi}{2}|x-y|$ and
$|\delta_\varphi(u-\tilde u)(0)|\leq\|u-\tilde u\|_{C^1}$. Thus,
subtracting \eqref{eq:radial-difference} for $u$ and $\tilde u$ and
using the reverse triangle inequality, we obtain
\begin{align}
  \Big| |T_u(x)-T_u(y)|-|T_{\tilde u}(x)-T_{\tilde u}(y)| \Big|
  \leq C\|u-\tilde u\|_{C^1}|x-y|.
\end{align}
Hence the corresponding integrands in \eqref{eq:boundary-potential}
differ by at most $C\|u-\tilde u\|_{C^1}|x-y|^{-1}$. Since
$u=\rho+\frac12\rho^2$ and $|x-y|^{-1}$ is integrable in $y$, the
map $\rho\mapsto\mathcal U(\rho)(0)$ is locally Lipschitz in $C^1$.
By rotation invariance,
$\mathcal U(\rho)(\theta)=\mathcal U(\rho(\cdot+\theta))(0)$.
Applying the Lipschitz estimate to two shifts and using
\begin{align}
  \|\rho(\cdot+\theta)-\rho(\cdot+\phi)\|_{C^1}
    \leq C\|\rho\|_{C^{1,\alpha}}|\theta-\phi|^\alpha
\end{align}
gives the first bound in \eqref{eq:boundary-est}, since
$\mathcal U(0)$ is constant. For $\Psi$, the change of variables
$y=T_u(y')$ gives an integral over $B_{r_*}$ in which only
$\gamma_\rho(\theta)$ depends on $\theta$. Differentiating under
the integral sign and using the smoothness of $R$ gives
$\|\Psi(\rho)-\Psi(0)\|_{C^1}\leq C\|\rho\|_{C^1}$.
The second bound in \eqref{eq:boundary-est} now follows from the
embedding $C^1(\mathbb S^1)\hookrightarrow C^{0,\alpha}(\mathbb S^1)$.

Let $\bar\varkappa_D$ denote the angular average of $\varkappa_D$.
Since the polynomial contribution $\psi_\eps$ is constant, subtracting
the average in \eqref{eq:cellEL} and using
\eqref{eq:boundary-est} and $\|\Psi(0)-\psi_\eps\|_{C^{0,\alpha}}
\leq C\eps^6$ gives
\begin{align}
  \|\varkappa_D-\bar\varkappa_D\|_{C^{0,\alpha}}
    \leq C\big(\|\rho\|_{C^{1,\alpha}}+\eps^7\big).
\end{align}
For $r(\theta)=r_*(1+\rho(\theta))$, the curvature is
\begin{align}
  \varkappa_D
  =\frac{r^2+2r_\theta^2-r r_{\theta\theta}}
         {(r^2+r_\theta^2)^{3/2}}.
\end{align}
Since $\rho\to0$ in $C^{2,\alpha}$ by Theorem~\ref{t:main}(i), the
curvature is uniformly bounded in $C^{0,\alpha}$. Solving for
$\rho_{\theta\theta}$, we obtain
$\rho_{\theta\theta}=1-r_*\varkappa_D+O(\|\rho\|_{C^{1,\alpha}})$
in $C^{0,\alpha}$. Subtracting the angular average and using
$\int_0^{2\pi}\rho_{\theta\theta}\,d\theta=0$ gives
\begin{align}
  \|\rho\|_{C^{2,\alpha}}
    \leq C\big(\|\rho\|_{C^{1,\alpha}}+\eps^7\big).
\end{align}
By interpolation and Young's inequality,
$C\|\rho\|_{C^{1,\alpha}}\leq\frac12\|\rho\|_{C^{2,\alpha}}
+C'\|\rho\|_{H^1}$. Absorbing the first term and using Step~3 gives
\begin{align}
  \|\rho\|_{C^{2,\alpha}}\leq C\eps^7
    =C\Big(\frac{\bar u}{m_*}\Big)^{7/2}.
\end{align}
This completes the proof of Theorem~\ref{t:exact}. \qed

\begin{proof}[Proof of Corollary~\ref{c:growingexact}]
  For $k\geq2$ set $\alpha_k:=1-{1\over k}$. Choose $\delta_k>0$ strictly
  decreasing to zero so that for $0<\bar u\leq\delta_k$ and every
  compatible $N\leq k$, Theorem~\ref{t:exact} applies with each
  exponent $\alpha_j$, $2\leq j\leq k$, and
  $\|\rho\|_{C^{2,\alpha_k}}\leq 1/k$. This is possible by the
  estimate in Theorem~\ref{t:exact}(i), since only finitely many
  pairs $(N,j)$ occur for each $k$.

  Set $\bar N(\bar u):=k$ for $\delta_{k+1}<\bar u\leq\delta_k$
  and $\bar N(\bar u):=0$ for $\bar u>\delta_2$. Given $\alpha\in(0,1)$,
  fix $j$ with $\alpha_j\geq\alpha$. For $k\geq j$ the estimate
  with exponent $\alpha_j$ gives the one with exponent $\alpha$,
  while $\|\rho\|_{C^{2,\alpha}}\leq C/k$ uniformly in $N$ and
  $\cR$ by the embedding of $C^{2,\alpha_k}(\mathbb S^1)$ into
  $C^{2,\alpha}(\mathbb S^1)$, whose norm is bounded independently
  of $k$. For the last assertion take the largest compatible
  $N\leq\bar N(\bar u)$. It tends to infinity since every $2k^2$
  is compatible.
\end{proof}

\section{Mass mismatch}
\label{sec:mismatch}

Recall that $e(m) := \inf\{E_\infty(\Omega) : |\Omega| = m\}$ and that
$\bar e$ is defined by \eqref{eq:split1d}.

\begin{lemma}
  \label{l:splitting}
  The function $e$ is continuous on $(0,\infty)$, and $e = \bar e$. The
  infimum in \eqref{eq:split1d} is attained.
\end{lemma}

\begin{proof}
  For $|\Omega| = m$, $t>0$,
  $E_\infty(t\Omega) = tP(\Omega) + {t^3\over 4\pi}V(\Omega)$. This lies
  between $\min(t,t^3)E_\infty(\Omega)$ and
  $\max(t,t^3)E_\infty(\Omega)$. Taking $t = (m'/m)^{1/2}$ shows that
  $e$ is continuous. Placing disks of areas $m_j\leq m_{c1}$ at mutual
  distances tending to infinity gives $e(m)\leq\bar e(m)$. Conversely,
  by \cite[Proposition~1.2]{np21},
  $e(m) = \sum_iE_\infty(\overline{\Omega}_i)$ for finitely many sets
  $\overline{\Omega}_i$, each of which minimizes \eqref{eq:var} at its
  own mass $m_i$, with $\sum_i m_i = m$. By Theorem~\ref{t:B},
  $m_i\leq m_{c1}$ and $\overline{\Omega}_i$ is a disk, so
  $e(m) = \sum_ie_B(m_i)\geq\bar e(m)$. This also shows that the
  infimum in \eqref{eq:split1d} is attained.
\end{proof}

The following lemma is the two-dimensional counterpart of
\cite[Proposition~4.3]{frank15}.

\begin{lemma}
  \label{l:window}
  For $N\geq2$, the set $W_N$ defined in Definition~\ref{d:window}
  is the open interval $(m_N^-,m_N^+)$ with endpoints
  $m_N^\pm = m_*\sqrt{1\pm N^{-1}}$. In particular,
  $W_N\subset(\pi^2/2,m_{c1})$.
\end{lemma}

\begin{proof}
  Write $e_B(m) = A\sqrt m + Bm^{3/2}$ with $A = 2\sqrt\pi$ and $B =
  4/(3\pi^{3/2})$, so that $A/B = m_*$ and $\sqrt2\,A/B = m_{c1}$.

  \emph{Step 1: removing the restriction $m_j\leq m_{c1}$.} For $m>0$,
  \begin{align}
    2e_B(m/2) - e_B(m) = (\sqrt2 - 1)\sqrt m\,\big(A - Bm/\sqrt2\big),
  \end{align}
  which is negative for $m > m_{c1}$. Hence every finite family of
  positive masses with sum $M$ can be turned into an admissible family
  for \eqref{eq:split1d} with no larger cost, by halving pieces larger
  than $m_{c1}$ finitely many times. So $\bar e(M)$ is also the
  infimum over all finite families of positive masses. In particular,
  a minimizing family for \eqref{eq:split1d}, which exists by
  Lemma~\ref{l:splitting}, also minimizes without the upper bound on
  $m$, and its pieces may exchange mass in both directions.

  \emph{Step 2: equal pieces.} Let $(m_j)$ be a minimizing family, and
  suppose that $m_i = x^2$ and $m_j = y^2$ for some $i,j$ with
  $x\neq y$. Then
  $t\mapsto e_B(x^2 + t) + e_B(y^2 - t)$ has a local minimum at $t = 0$,
  so $e_B'(x^2) = e_B'(y^2)$ and $e_B''(x^2) + e_B''(y^2)\geq0$. Since
  $e_B'(s^2) = {1\over 2s}A + {3\over 2}Bs$, the first condition gives $A = 3Bxy$.
  Since $e_B''(s^2) = -{1\over 4s^3}A + {3\over 4s}B$, it then gives
  \begin{align}
    e_B''(x^2) + e_B''(y^2) = {3B\over4}\,(x - y)\big(x^{-2} - y^{-2}\big)
    < 0,
  \end{align}
  a contradiction. Hence all pieces of a minimizing family are equal.

  \emph{Step 3: the number of pieces.} The cost of $K$ equal pieces is
  $c(K) := Ke_B(M/K) = A\sqrt{MK} + BM^{3/2}K^{-1/2}$, and
  \begin{align}
    c(K+1) - c(K) = \big(\sqrt{K+1} - \sqrt K\big)\sqrt M\,\Big(A -
    {BM\over\sqrt{K(K+1)}}\Big).
  \end{align}
  This is negative if $M > m_*\sqrt{K(K+1)}$ and positive if
  $M < m_*\sqrt{K(K+1)}$. Since $K\mapsto\sqrt{K(K+1)}$ is increasing,
  $K=N$ is the unique minimizer of $c$ if and only if
  $m_*\sqrt{(N-1)N} < M < m_*\sqrt{N(N+1)}$. Dividing by $N$, we
  obtain the equivalent condition $m\in(m_N^-,m_N^+)$ on the mean
  droplet mass $m=M/N$, where $m_N^\pm=m_*\sqrt{1\pm N^{-1}}$.
  At the endpoints the minimum is
  attained by two numbers of pieces: at $m = m_N^-$, i.e.\ $M =
  m_*\sqrt{(N-1)N}$, by $N-1$ and $N$ equal pieces, and at $m =
  m_N^+$, i.e.\ $M = m_*\sqrt{N(N+1)}$, by $N$ and $N+1$ equal
  pieces.

  Thus $W_N = (m_N^-,m_N^+)$ by Definition~\ref{d:window}. The
  inclusion follows since for $N\geq2$ we have
  $m_N^-\geq m_*/\sqrt2 > \pi^2/2$ and
  $m_N^+\leq m_*\sqrt{3/2} < m_*\sqrt2 = m_{c1}$.
\end{proof}

\begin{lemma}
  \label{l:circlesm}
  Lemma~\ref{l:circles} remains true if the hypothesis
  $E_\infty(\Omega_n) - f^*|\Omega_n|\to0$ is replaced by
  $E_\infty(\Omega_n) - e(|\Omega_n|)\to0$ and $|\Omega_n|\to m\in
  (0,m_{c1}]$, and the conclusion is that for $n$ large
  $\Omega_n - x_n = r_m D_{\rho_n}$ and
  $\|\rho_n\|_{C^{2,\alpha}}\to0$.
\end{lemma}

\begin{proof}
  The proof of Lemma~\ref{l:circles} applies verbatim, except in the
  identification of the $L^1$ limit $\Omega$. Here $|\Omega| = m$ and,
  by continuity of $e$, $E_\infty(\Omega)\leq\lim e(|\Omega_n|) = e(m)$.
  So $\Omega$ minimizes \eqref{eq:var} at mass $m\leq m_{c1}$, and by
  Theorem~\ref{t:B} it is the disk of radius $r_m$ centered at $0$.
  Moreover $P(\Omega_n)\to e_B(m) - {1\over 4\pi}V(B_{r_m}) = 2\pi r_m$, and
  the rest of the proof is unchanged with $r_*$ replaced by $r_m$.
\end{proof}

\begin{proof}[Proof of Theorem~\ref{t:mismatch}]
  \emph{(i)} We go through Sections~\ref{sec:per}
  and~\ref{sec-mainproof} with $m_*$, $r_*$ replaced by $m$, $r_m$.

  In Lemma~\ref{l:upper}, the test configuration consists of disks of
  radius $r_m$ at the points $\ell y_i$. It gives
  $\min E_L\leq Ne_B(m) + \frac{Nm^2}{2\pi}w_\Lt\ell^{-1} + C\ell^{-3}$.
  Lemma~\ref{l:regunif} uses Lemma~\ref{l:upper} only through the
  bound $P(\Omega)\leq C$, so it holds unchanged.

  In Step~1 of Section~\ref{sec-mainproof}, we replace the subtraction
  of $f^*M$ by the following. By Lemma~\ref{l:splitting},
  $E_\infty(\Omega_i)\geq e(m_i) = \bar e(m_i)$. Concatenating
  near-optimal families shows that $\sum_i\bar e(m_i)\geq\bar e(M)$,
  and $\bar e(M) = Ne_B(m)$ because $m\in W_N$. Combining this with
  \eqref{eq:basic} and the upper bound gives
  \begin{align}
    \label{eq:budgetm}
    \sum_i\big(E_\infty(\Omega_i) - e(m_i)\big) + \Big(\sum_i\bar e(m_i)
    - \bar e(M)\Big) + {1\over4\pi}\sum_{i\neq j}\iint_{\Omega_i\times
    \Omega_j}{dx\,dy\over|x-y|_L}\leq C\ell^{-1},
  \end{align}
  with all three terms nonnegative.

  In Step~2, a component with $m_i\leq \underline m$ satisfies
  $E_\infty(\Omega_i) - e(m_i)\geq {2\pi\over\varkappa_0} - e_B(\underline m)\geq{\pi\over\varkappa_0}$,
  provided $\underline m$ is so small that $e_B(\underline m)\leq\pi/\varkappa_0$. This
  contradicts \eqref{eq:budgetm}, so $m_i > \underline m$ for all $i$, and
  $K\leq M/\underline m$. Along any sequence $\ell\to\infty$ we may assume, after
  passing to a subsequence, that $K$ is fixed and $m_i\to m_i^\infty\geq
  \underline m$. Lemma~\ref{l:circles} applies to each component, after the
  following modification. As in the proof of Lemma~\ref{l:circlesm},
  the $L^1$ limit of the $i$-th component minimizes \eqref{eq:var} at
  mass $m_i^\infty$. By Theorem~\ref{t:B}, $m_i^\infty\leq m_{c1}$ and
  $e(m_i^\infty) = e_B(m_i^\infty)$. By \eqref{eq:budgetm} and continuity of
  $\bar e = e$, the family $(m_i^\infty)$ attains $\bar e(M)$. Since
  $m\in W_N$, $K = N$ and $m_i^\infty = m$ for all $i$. Lemma~\ref{l:circlesm}
  then shows that each component is $C^{2,\alpha}$-close to a disk of
  radius $r_m$. Since the limit does not depend on the subsequence,
  this holds as $\ell\to\infty$.

  Steps~3--6 of Section~\ref{sec-mainproof} apply with $m$ in place of
  $m_*$. By Lemma~\ref{l:window}, $\pi^2/2<m<m_{c1}$. The lower bound
  gives $e_B''(m)>0$, which we use in Step~4 together with
  $e_B'(m)\sum_i\delta_i = 0$. The upper bound allows us to apply
  Theorem~\ref{t:B} since $m_i\to m$.  The expansion
  \eqref{eq:expansionm} follows as in Step~6, and dividing by
  $|\T_L| = Nm/\bar u$ gives the energy per unit area.

  \emph{(ii)} Apply Section~\ref{sec:exact} with $m$ in place of
  $m_*$, $r_m$ in place of $r_*$ and $\eps=\sqrt{\bar u/m}$. In
  \eqref{eq:diskcoercive} we have $e_B''(m)>0$ as in (i) and
  $1-\frac{\Xi m}{4\pi^2}>0$ since $m<m_{c1}<4\pi^2/\Xi$.
  The interaction at the undeformed
  disks is $\mathcal J_0(\zeta,0)=2Nm^2 w(\{y_i^\cR+\zeta_i\})$,
  so $(\mathrm{ND}_N)$ gives the same control of the centers.
  Part (i) replaces Theorem~\ref{t:main} in the proof of
  Theorem~\ref{t:exact}. The final estimate becomes
  $\|\rho\|_{C^{2,\alpha}}\leq C(\bar u/m)^{7/2}$.

  \emph{Uniformity in $m$.} Fix a compact interval $I\subset W_N$.
  The perimeter and regularity bounds above are uniform on $I$, since
  $M=Nm$ stays bounded and bounded away from zero. In the compactness
  argument for (i), let $\bar u_n\to0$ and allow the prescribed
  mean masses $m_n$ to vary in $I$.
  After passing to a subsequence we have $m_n\to m_\infty\in I$ and
  $\ell_n\to\infty$. By \eqref{eq:budgetm} and continuity of $\bar e$,
  the limiting component masses attain $\bar e(Nm_\infty)$. Thus
  there are exactly $N$ of them, all equal to $m_\infty$. Since
  $r_{m_n}\to r_{m_\infty}$, Lemma~\ref{l:circlesm} gives the same
  convergence relative to the disks of radius $r_{m_n}$. The remaining
  estimates in (i) are uniform since $e_B''$ is bounded away from zero
  on a neighborhood of $I$ and $\max I<m_{c1}$.

  For (ii), $e_B''(m)$ and $1-\frac{\Xi m}{4\pi^2}$ in
  \eqref{eq:diskcoercive} are bounded away from zero on $I$, as is
  $m^2$ in the estimate for the centers. The geometric median condition is independent of $m$.
  The remaining estimates are uniform since $r_m$ stays in a compact
  subinterval of $(0,\infty)$ and there are only finitely many
  compatible rotations modulo $\pi/3$. Thus the neighborhood in
  Lemma~\ref{l:jointconvex} and the threshold for $\bar u$ can be
  chosen independently of $m\in I$.
\end{proof}

\begin{proof}[Proof of Corollary~\ref{c:boxsizes}]
  By \eqref{eq:ellm} and \eqref{eq:boxsizes}, the mean droplet mass is
  $m=\sqrt3\,\bar u L^2/N=m_*(L/L_*)^2$. As $L$ runs from $L_-$ to
  $L_+$, $m$ therefore ranges over the closed interval with endpoints
  $m_*\sqrt{1\pm(1-\eta)N^{-1}}$. This interval is independent of $\bar u$
  and lies strictly inside $W_N$ by \eqref{eq:WN}. By the uniformity
  statement in Theorem~\ref{t:mismatch}(ii), with $\alpha=1/2$, we may
  therefore choose $\bar u_0=\bar u_0(N,\eta)>0$ independently of $m$
  in this interval. This proves the first assertion.

  For the second assertion, let $N=N(\bar u)$ be the largest compatible
  integer satisfying
  \begin{align}
    \label{eq:boxchoice}
    N<\bar u^{-1/2}, \qquad \bar u\leq\bar u_0(N,\eta).
  \end{align}
  To see that $N(\bar u)$ is well defined for sufficiently small
  $\bar u$ and tends to infinity as $\bar u\to0$, observe that any
  fixed compatible integer $K$ satisfies \eqref{eq:boxchoice}
  whenever $\bar u$ is small enough
  depending on $K$. Thus for all sufficiently small $\bar u$, the
  maximum exists and $N(\bar u)\geq K$. The claim follows since $K$
  can be arbitrarily large.

  Since $\bar u\leq\bar u_0(N,\eta)$ by \eqref{eq:boxchoice}, the
  first assertion applies to this choice of $N$. Expanding
  \eqref{eq:boxsizes}, we obtain
  \begin{align}
    \frac{L_+-L_-}{L_*}\sim\frac{1-\eta}{2N}\to0.
  \end{align}
  Since $L_*=\sqrt{Nm_*/(\sqrt3\,\bar u)}$ and \eqref{eq:boxchoice}
  gives $\bar u N<\sqrt{\bar u}\to0$, it follows that
  \begin{align}
    L_+-L_-\sim\frac{1-\eta}{2}
    \sqrt{\frac{m_*}{\sqrt3\,\bar u N}}\to\infty,
  \end{align}
  which concludes the proof.
\end{proof}

\paragraph*{Acknowledgements.}

C.B.M. is a member of INdAM/GNAMPA and acknowledges the MUR Excellence
Department Project awarded to the Department of Mathematics,
University of Pisa, CUP I57G22000700001. This work was done with the
assistance of AI tools (Claude Opus 5.5 and GPT-6.3 Astra), and the
author gratefully acknowledges support from Anthropic via Claude Team
plan for research labs and from OpenAI via ChatGPT for Academic
Researchers. The author takes full responsibility for the paper's
content.

\appendix

\section{The periodic Coulomb kernel}
\label{sec-app}

In this appendix we collect some elementary properties of the kernels
$G_\Lambda$ defined in \eqref{eq:GT}. In Lemmas~\ref{l:kernel}
and~\ref{l:expand} we take $L=\ell L_N$ with $N$ fixed.

\begin{lemma}[Kernel estimates]
  \label{l:kernel}
  There exists $C = C(N) > 0$ such that for $\ell\geq1$:
  \begin{enumerate}
  \item[(a)] $\big|G_L(x) - |x|_L^{-1}\big| \leq C\ell^{-1}$ for all
    $x \in \T_L\setminus\{0\}$;
  \item[(b)] $|R_L(0)|\leq C\ell^{-1}$, and $|\nabla R_L(x)|\leq
    C\ell^{-2}$ and $|D^2R_L(x)|\leq C\ell^{-3}$ for $|x| \leq \ell/2$;
  \item[(c)] for each $a\in(0,1)$ there is $C_a = C_a(N)>0$ with
    $|\nabla G_L(x)|\leq C_a\ell^{-2}$ and $|D^2 G_L(x)| \leq
    C_a\ell^{-3}$ whenever $|x|_L \geq a\ell$.
  \end{enumerate}
\end{lemma}

\begin{proof}
  By \eqref{eq:scaling} it suffices to take $\ell = 1$, i.e.\ the fixed
  torus $\T_{L_N}$. There $G_{L_N}(y) - |y|_{L_N}^{-1}$ is continuous on
  $\T_{L_N}\setminus\{0\}$ and extends continuously to $0$ by
  \eqref{eq:RT}, so it is bounded. $R_{L_N}$ is smooth on
  $\{|y|\leq1/2\}$, since the nearest nonzero period has length
  $L_N > 1/2$, and $G_{L_N}$ is smooth away from the periods, with
  bounded derivatives on $\{|y|_{L_N}\geq a\}$.
\end{proof}

\begin{lemma}[Multipole expansion]
  \label{l:expand}
  Let $\omega_1,\dots,\omega_K\subset\T_L$ be pairwise disjoint
  connected sets of positive masses $m_i$ admitting bounded lifts
  $\tilde\omega_i\subset\R^2$ of diameter at most $\bar d$. Put
  $x_i:=p_L(x_{\tilde\omega_i})$ and $V(\omega_i):=V(\tilde\omega_i)$.
  Suppose that $|x_i-x_j|_L\geq a\ell$ for $i\neq j$ and some $a\in(0,1)$.
  Then, for $\ell\geq4\bar d/a$ and with constants depending on $a$,
  $\bar d$, $K$ and $\max m_i$,
  \begin{align}
    \iint_{\omega_i\times \omega_i}G_L &= V(\omega_i) + m_i^2R_L(0) + O(\ell^{-3}),\\
    \iint_{\omega_i\times \omega_j}G_L &= m_i m_jG_L(x_i-x_j) + O(\ell^{-3}) \qquad
    (i\neq j).
  \end{align}
\end{lemma}

\begin{proof}
  In the proof we identify each $\omega_i$ with $\tilde\omega_i$
  and $x_i$ with $x_{\tilde\omega_i}$. For $x,y\in\omega_i$, Taylor
  expansion of $R_L$ at $0$, where
  $\nabla R_L(0) = 0$ because $R_L$ is even, together with
  Lemma~\ref{l:kernel}(b), gives
  $R_L(x-y) = R_L(0) + O(\bar d^2\ell^{-3})$.

  For $x\in \omega_i$ and $y\in \omega_j$, write $x = x_i + \xi$ and
  $y = x_j + \eta$. Then
  \begin{align}
    G_L(x-y) = G_L(x_i-x_j) + \nabla G_L(x_i - x_j)\cdot(\xi-\eta) +
    O\big(|\xi-\eta|^2 \sup|D^2G_L|\big),
  \end{align}
  with the supremum taken over the segment, which stays at distance at
  least $a\ell - 2\bar d\geq a\ell/2$ from the periods. The linear term
  integrates to zero by the choice of barycenters.
  Lemma~\ref{l:kernel}(c), with $a/2$ in place of $a$, bounds the
  remainder.
\end{proof}

\begin{lemma}[Periodization]
  \label{l:cell}
  Let $\Lambda\subset\Lambda'$ be lattices in $\R^2$, and let
  $N' := |\R^2/\Lambda|/|\R^2/\Lambda'|$. Then
  \begin{align}
    \label{eq:periodize}
    \sum_{p \in\Lambda'/\Lambda}G_\Lambda(x + p) = G_{\Lambda'}(x)
    \qquad\text{for } x\notin\Lambda' .
  \end{align}
  Consequently, if $A\subset\R^2/\Lambda'$ is a set of finite perimeter
  and $\Omega_A\subset\R^2/\Lambda$ is its $\Lambda'$-periodic
  extension, then
  \begin{align}
    \label{eq:cell}
    \cE_\Lambda(\Omega_A) = N'\,\cE_{\Lambda'}(A).
  \end{align}
\end{lemma}

\begin{proof}
  In the Fourier series
  $G_\Lambda(x) = \sum_{k\in\Lambda^*\setminus\{0\}}
  \frac{1}{|\R^2/\Lambda|\,|k|}e^{2\pi ik\cdot x}$, summing
  $e^{2\pi ik\cdot(x+p)}$ over $p\in\Lambda'/\Lambda$ gives
  $N'e^{2\pi ik\cdot x}$ if $k\in(\Lambda')^*$ and $0$ otherwise. Since
  $N'/|\R^2/\Lambda| = 1/|\R^2/\Lambda'|$, this gives
  \eqref{eq:periodize} in the sense of distributions, and hence
  pointwise away from $\Lambda'$, where both sides are smooth. The
  perimeter of $\Omega_A$ is $N'$ times that of $A$. For the Coulombic
  term, write $\R^2/\Lambda = \bigcup_{p\in\Lambda'/\Lambda}(p + Q)$
  with $Q$ a fundamental domain of $\Lambda'$, and use
  \eqref{eq:periodize}:
  \begin{align}
    \iint_{\Omega_A\times\Omega_A}G_\Lambda(x-y)\,dx\,dy
    &= N'\int_{A}\sum_{p\in\Lambda'/\Lambda}\int_{A}G_\Lambda(x - y -
      p)\,dy\,dx \notag \\
    &= N'\iint_{A\times A}G_{\Lambda'}(x-y)\,dx\,dy .
  \end{align}
  This concludes the proof.
\end{proof}

\bibliographystyle{plain}

\bibliography{../nonlin,../stat,../mura}

\end{document}